\documentclass{agn_article}
\usepackage[bibtex,lastauthorbreak=true]{agn_all}
\usepackage{graphicx}
\usepackage[hidelinks]{hyperref}
\usepackage{caption}

\newcommand{\gred}{g^{\rm red}}
\newcommand{\gredhat}{\ghat^{\,\rm red}}
\newcommand{\gredtilde}{\gtilde^{\,\rm red}}
\newcommand{\TBiot}{T_{\rm Biot}}
\newcommand{\tBiot}{t_{\rm Biot}}
\newcommand{\citet}[2][]{\citeauthor{#2} \cite[#1]{#2}}

\makeatletter
\def\@authors@readnextauthorchar#1{%
	\edef\@authors@currentauthorargument{#1}%
	\ifx\@authors@currentauthorargument\empty%
		\@authors@lastauthorprefix%
		\@authors@printauthor{\@authors@temp@authorlabel}%
		\def\@authors@temp@authorlabel{}%
		\def\@authors@authorprefix{}% 
		\def\@authors@lastauthorprefix{}% 
	\else%
		\ifx\@authors@currentauthorargument\@authors@authorlabelseparator%
			\@authors@authorprefix%
			\gdef\@authors@corresponding{\corresponding}% 
			\@authors@printauthor{\@authors@temp@authorlabel}%
			\def\@authors@temp@authorlabel{}%
			\def\@authors@authorprefix{,\quad~}% 
			\def\@authors@lastauthorprefix{\protect\\ \quad \if@authors@german und\else and\fi \protect\\ \quad}%
		\else%
			\edef\@authors@temp@authorlabel{\@authors@temp@authorlabel\@authors@currentauthorargument}%
		\fi%
		\expandafter\@authors@readnextauthorchar%
	\fi%
}
\makeatother

\begin{document}
\title{Avoiding the Treloar--Kearsley bifurcation: a further constitutive condition in idealized isotropic incompressible nonlinear elasticity?}

\defineaffiliation{portsmouth}{
	 Cardiovascular Engineering Research Lab (CERL), School of Electrical and Mechanical Engineering, University of Portsmouth, Anglesea Road, Portsmouth, PO1 3DJ, United Kingdom
}
\defineauthor{benam}{Afshin~Anssari-Benam}{portsmouth}{afshin.anssari-benam@port.ac.uk}

\makeatletter
\def\@authors@lastauthorprefix{\quad and \\}
\makeatother

\knownauthors[vossd]{vossd,benam,martin_e,neff}

\maketitle

\begin{abstract}
    \noindent
    We recall that in incompressible nonlinear elasticity, asymmetric equal-load states of a homogeneous square sheet are excluded if the elastic energy depends only on $I_1$ and is strictly increasing with respect to $I_1$.
    If the energy is additionally convex in $I_1$, the reduced energy is strictly convex, and such models may also satisfy other constitutive requirements such as polyconvexity and true-stress--true-strain monotonicity.
    Conversely, every strictly increasing $I_2$-only model possesses the same universal local Treloar--Kearsley degeneracy at the radial stretch $\lambda=\sqrt[6]{3}$, which in this particular class is accompanied by an actual asymmetric equal-load branch.

    For general incompressible elastic energies depending on both $I_1$ and $I_2$, we derive sufficient conditions to exclude Treloar--Kearsley bifurcations emerging from radial solutions.
    We further show that strict convexity of the reduced energy is not necessary for this purpose by constructing non-convex reduced energies without radial TK-degeneracy.
    Moreover, we construct a marginal mathematical counterexample with zero infinitesimal shear modulus whose symmetry-breaking stiffness vanishes along the entire radial tensile branch without generating any asymmetric equal-load state.
    Analogous criteria are derived for energies expressed directly in the principal stretches.
    We also discuss the mechanical, experimental, and philosophical concepts connected to this bifurcation.
\end{abstract}

{\parskip=-0.4mm\tableofcontents}

%
%
%%%%%%%%%%%%%%%%%%%%%%%%
\section{Introduction}
Dead-load boundary-value problems in finite elasticity may admit multiple equilibrium configurations even under highly symmetric loading.
The Treloar--Kearsley problem is unusual in that the competing symmetric and symmetry-breaking states remain homogeneous, in contrast to geometric instabilities such as buckling or wrinkling, where a homogeneous state typically loses stability towards a spatially non-homogeneous deformation.

Two classical examples of non-unique homogeneous deformations under symmetric dead loading are the biaxial stretching of a rubber sheet and the deformation of an elastic cube.
The former was studied experimentally by Treloar \cite{treloar1948stresses,treloar1975physics} and analysed by Kearsley \cite{kearsley1986asymmetric}, while the latter was introduced by Rivlin \cite{rivlin1948,rivlin1974stability}.
In both dead-load problems, symmetric loads may correspond to multiple homogeneous deformations, including asymmetric states.
This feature has been thought surprising by a number of authors.

\begin{figure}[h!]
    \centering
    \includegraphics[width=0.49\linewidth]{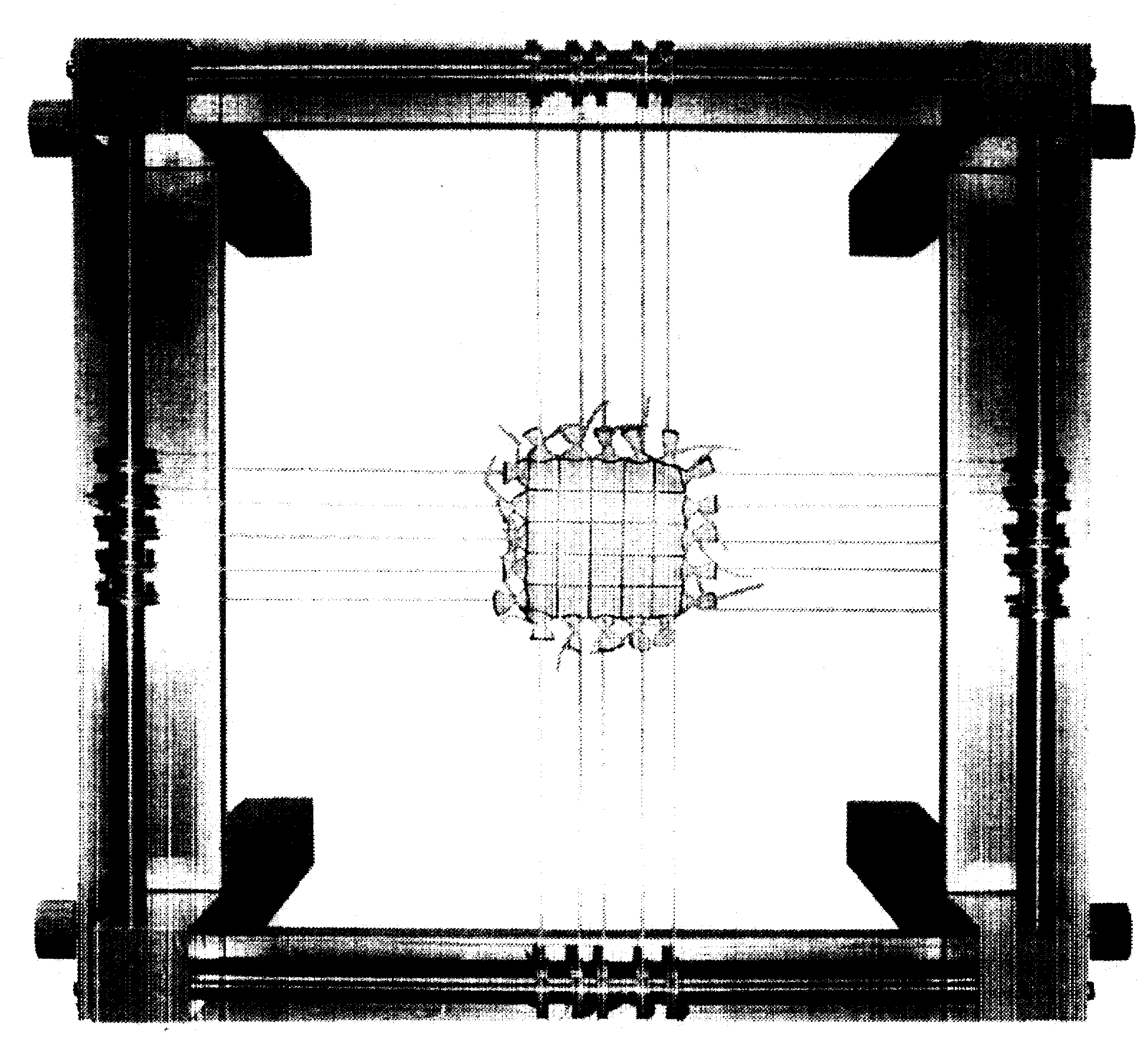}
    \hfill
    \includegraphics[width=0.45\linewidth]{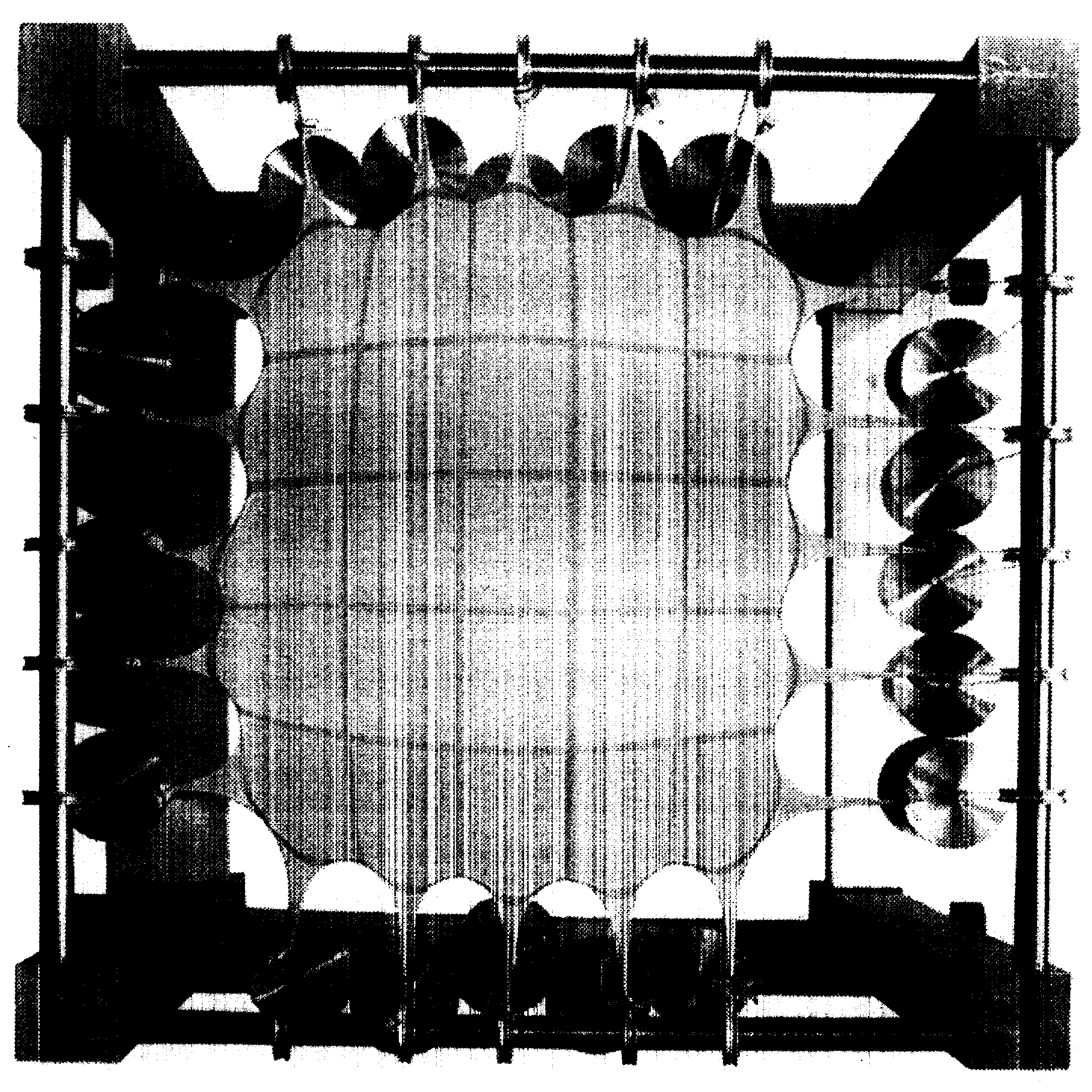}
    \caption{Images reproduced from Batra et al.\ \cite{batra2005}: Experimental setup and bifurcated configuration with a critical equibiaxial stretch of approximately $\lambda\approx3.1$.}
    \label{fig:experimentBarta}
\end{figure}

The Treloar--Kearsley bifurcation (TK-bifurcation in short) concerns the mechanical response of a square membrane subjected to equal dead loads (weights) on its two lateral sides, see Figure~\ref{fig:experimentBarta}.
Usually, this is modelled assuming incompressible, isotropic, nonlinear elasticity, and the membrane is under plane stress.
For a homogeneous material, one expects a homogeneous deformation as a solution of the boundary-value problem.
Thus, the problem is reduced to an algebraic system of equations connecting the (equal) dead loads and the two load stresses $t_1$ and $t_2$ (the Biot stress components) with the in-plane stretches $\lambda_1$ and $\lambda_2$.
Under the plane-stress normalization $t_3^{\rm ps}=0$ (see Appendix \ref{app:planeStressBiot}), the problem reads
\begin{equation}
    \tBiot^{\rm red}(\lambda_1,\lambda_2)
    =\matr{t_1^{\rm ps}(\lambda_1,\lambda_2)\\t_2^{\rm ps}(\lambda_1,\lambda_2)}
    =\alpha\matr{1\\1},
    \label{eq:introDefinition}
\end{equation}
where the parameter $\alpha>0$ allows us to sweep through the applied dead loading. While we do not discuss the case in this work, it is also possible to introduce a biaxiality ratio $0\leq\beta\leq1$ and consider the applied loading $\alpha\.(1,\beta)^T$ instead \cite{ciambella2026stable}.

Kearsley \cite{kearsley1986asymmetric} was the first to observe that for certain constitutive choices, the dead loading \eqref{eq:introDefinition} may have non-radial solutions $\left(\lambda_1 \neq \lambda_2\right)$ under sufficiently large loading.  
He writes: \enquote{For any reasonable elastic material the [equibiaxial] loading [of a thin rectangular sheet under plane stress] will certainly correspond to some [homogeneous] symmetric stretching but, it is shown here that depending on the form of the [elastic] strain energy function and for some values of [dead] load an asymmetric [homogeneous] stretching can equilibrate the symmetric loading as well as the more obvious symmetric stretching.}
In the same paper, Kearsley refers to Treloar's work \cite{treloar1948stresses} where such a bifurcation seems to have been observed experimentally. 
The Treloar--Kearsley instability has subsequently been investigated and extended in various constitutive settings \cite{li2020kearsley,wineman2024treloar, Steigmann_TK, Eriksson_TK, Fu_TK, Wineman_TK, Sharma_TK, Jemiolo_TK, hoger1991dead,ogden1987stability}.
A strong global constitutive requirement is the injectivity of the stress-stretch mapping
\begin{equation}
    (\lambda_1,\lambda_2)\mapsto\tBiot^{\rm red}(\lambda_1,\lambda_2)\,.
    \label{eq:introInvertibility}
\end{equation}
A stronger condition, discussed by Ogden \cite[p.~91]{Ogden_Biomech} in connection with material stability, is strict monotonicity of this mapping, i.e.
\begin{equation} 
    \iprod{\tBiot^{\rm red}(\lambda_1,\lambda_2)-\tBiot^{\rm red}(\lambdabar_1,\lambdabar_2),
    \matr{\lambda_1-\lambdabar_1\\\lambda_2-\lambdabar_2}}>0 
    \qquad
    \forall\matr{\lambda_1\\\lambda_2}\neq\matr{\lambdabar_1\\\lambdabar_2}.
    \label{eq:introMonotonicity}
\end{equation}
Strict monotonicity \eqref{eq:introMonotonicity} implies injectivity \eqref{eq:introInvertibility}.
Either condition excludes any two distinct homogeneous deformation states corresponding to the same pair of dead loads and therefore, in particular, excludes all asymmetric equal-load states.
In hyperelasticity, the plane-stress Biot stress is generated by a reduced energy $\gred\col\Rp^{2}\to\R$, obtained by incorporating the incompressibility constraint $\det F=\lambda_1\lambda_2\lambda_3=1$, i.e.\ $\lambda_3=\frac{1}{\lambda_1\lambda_2}$, and defining
\begin{equation}
    \gred(\lambda_1,\lambda_2)\colonequals
    W^{\rm inc}\left(\lambda_1,\lambda_2,\frac{1}{\lambda_1\lambda_2}\right).
    \label{eq:W_inc}
\end{equation}
The corresponding in-plane Biot stresses satisfy
\begin{equation}
    \tBiot^{\rm red}(\lambda_1,\lambda_2)=\D\gred(\lambda_1,\lambda_2)\,,
\end{equation}
so that strict monotonicity of the stress-stretch mapping is equivalent to strict convexity of $\gred$.
A different constitutive requirement is obtained when the energy is expressed in terms of the logarithmic principal stretches.
Introducing $\xi_i=\log\lambda_i$, the stress measure conjugate to $\xi_i$ is the corresponding principal Kirchhoff stress $\tau_i=\lambda_i\.t_i^{\rm ps}$.
Convexity of the reduced energy in the logarithmic stretches therefore corresponds to monotonicity of the Kirchhoff stress with respect to the logarithmic strain, i.e.\ Hill's inequality for incompressibility.
This condition is not equivalent to convexity of $\gred$ in the principal stretches.

Strict convexity of $\gred$ is a particularly strong sufficient condition, since it yields global injectivity of the plane-stress stress-stretch mapping and therefore excludes any multiplicity of homogeneous dead-load equilibria.
The latter complete exclusion of bifurcation, through the requirement of strict convexity for $\gred$, however, appears to be too restrictive.
In the following, we will therefore mostly content ourselves with requiring positive local stiffness of the radial solution $\lambda_1=\lambda_2$ in the symmetry-breaking Treloar--Kearsley mode.
Accordingly, three distinct notions have to be carefully separated.
First, injectivity of the full plane-stress stress-stretch mapping
\begin{equation}
    (x,y)\mapsto\tBiot^{\rm red}(x,y)=\D\gred(x,y)
\end{equation}
is a global uniqueness requirement: no two distinct homogeneous deformation states may correspond to the same pair of dead loads.
Second, the Treloar--Kearsley problem only concerns equal dead loads and therefore the substantially weaker nonlinear condition
\begin{equation}
    \Phi(x,y)
    \colonequals\D\gred_1(x,y)-\D\gred_2(x,y)=0\,.
\end{equation}
An asymmetric equal-load state is a solution of this equation with $x\neq y$, while an actual Treloar--Kearsley branch is an asymmetric solution branch connected to the radial branch $x=y$.
Third, the local condition
\begin{equation}
    \omega_{\rm TK}(s)=0
\end{equation}
only describes the loss of incremental stiffness in the symmetry-breaking direction $(1,-1)$ at the radial state $(s,s)$.
Thus, an actual Treloar--Kearsley branch can emerge from $(s,s)$ only if $\omega_{\rm TK}(s)=0$, but the converse is not true in general.
Likewise, $\omega_{\rm TK}(s)>0$ excludes a local symmetry-breaking bifurcation at $(s,s)$ without implying global injectivity of the stress-stretch mapping.
These three levels: global injectivity, the nonlinear equal-load equation, and its local symmetry-breaking linearization will be kept separate throughout the following analysis.

Related global monotonicity conditions may be formulated directly in terms of $U$ or $\log U$.
In compressible hyperelasticity, strict convexity of $U\mapsto W(U)$ implies strict monotonicity of the Biot-stress mapping.
This requirement is not naturally compatible with the incompressible limit, since the constraint set $\det U=1$ is non-convex \cite{agn_voss2026TBiotLog}.
By contrast, convexity in the logarithmic strain $\log U$ is compatible with incompressibility because
\begin{equation}
    \det U=1\qquad\implies\qquad\tr(\log U)=0\,,
\end{equation}
which is a linear constraint in $\log U$ \cite{agn_neff2015exponentiatedI,agn_neff2015geometry}.
This gives Hill's inequality and the associated monotonicity of the Kirchhoff stress with respect to the logarithmic strain.

With respect to our guiding question, incompressible Neo--Hookean energies provide a simple example for which $\gred$ is strictly convex\footnote{%
Convexity of the full three-dimensional energy, or injectivity of the three-dimensional Biot-stress mapping, is substantially stronger than convexity of the reduced energy $\gred$ on the incompressible plane-stress manifold.
For example, consider
$W(U)=\frac{\mu}{2}(\norm{U}^2-3)+k(\det U-1)^2$, with $\mu,k>0$.
On $\det U=1$, the second term vanishes identically and
$\gred(x,y)=\frac{\mu}{2}\bigl(x^2+y^2+\frac{1}{x^2\.y^2}-3\bigr)$ is strictly convex on $\Rp^2$.
However, along the purely volumetric path $U=t\.\id$, we have
\begin{align*}
    W(t\.\id)
    &=\frac{3\mu}{2}\.(t^2-1)+k\.(t^3-1)^2,
    &\ddtsq W(t\.\id)
    &=3\.\mu+6\.k\.t\.(5\.t^3-2)\,,\\
    \TBiot(t\.\id)
    &=\left[\mu\.t+2\.k\.t^2(t^3-1)\right]\id\,,
    &\ddt\left[\mu\.t+2\.k\.t^2(t^3-1)\right]
    &=\mu+2\.k\.t\.(5\.t^3-2)\,.
\end{align*}
The negative contribution is extremal at $t_\ast=\frac{1}{\sqrt[3]{10}}$, so that
$\left.\ddtsq W(t\.\id)\right|_{t=t_\ast}\!\!\!=3\.\mu-\frac{9}{\sqrt[3]{10}}\.k$.
Thus, for $\frac{k}{\mu}>\frac{\sqrt[3]{10}}{3}$, neither convexity of the full energy nor monotonicity of the full Biot-stress mapping holds, although the reduced incompressible plane-stress energy remains strictly convex.}
and asymmetric equal-load states are therefore excluded globally.
By contrast, every two-parameter Mooney--Rivlin model with positive parameters encounters a local radial TK-degeneracy at a finite tensile stretch, and the classical Kearsley analysis gives the corresponding asymmetric branch.
More generally, we show below that strictly increasing $I_1$-only energies exclude asymmetric equal-load states globally, whereas every strictly increasing $I_2$-only energy possesses the same universal local TK-degeneracy at
\begin{equation}
    s_{\rm TK}=\sqrt[6]{3}\approx1.20094\,,
\end{equation}
which in this particular class is accompanied by an actual asymmetric equal-load branch.
We therefore investigate constitutive conditions of different strength, ranging from local TK-non-degeneracy along the radial branch to global injectivity of the complete plane-stress stress-stretch mapping.
Their mechanical relevance is discussed in light of the experimental and conceptual considerations in Section~\ref{sec:experimental} and Section~\ref{sec:philosophical}, as well as their possible use in automated constitutive model discovery.

For a hypothetical perfectly isotropic, reversible and incompressible hyperelastic material, there remains little constitutive motivation for deliberately allowing a Treloar--Kearsley bifurcation.
Real elastomers, however, may depart from these idealizations through viscoelasticity, damage, deformation-induced anisotropy or slight compressibility, particularly at the large stretches relevant to the TK-problem.

We are then able to suggest a number of useful constitutive conditions that preclude the Treloar--Kearsley bifurcation from the radial solution, and we discuss the interconnections between these requirements.

At this point, it may also be informative to note the phrase ``reasonable elastic material'' in Kearsley's words. 
It is customary to adopt the framework of hyperelasticity to investigate and model the finite deformation of reasonable soft materials. 
Hyperelasticity, however, is a very flexible and broad concept, encompassing features such as limiting stretch \cite{gent1996new} or intrinsic softening \cite{Afshin_Softening}.
By devising constitutive conditions such as those that the current contribution is concerned with, we are leveraging \textit{ideal} elasticity, which by nature does not admit as broad a set of models as does the general hyperelasticity framework.

%
%
%
%%%%%%%%%%%%%%%%%%%%%%%%%%%%%%%%%%%%%%%%%%%%%%%%%%%%%%%

\section{Experimental evidence for the TK-bifurcation}\label{sec:experimental}
Experimental observation of the Treloar--Kearsley bifurcation is particularly challenging \cite{haslach2000constitutive}, since the instability occurs at large biaxial stretches and requires approximately equal dead loads in both principal directions. 
Treloar's classical biaxial experiments on rubber sheets \cite{treloar1948stresses} were later reconsidered by Kearsley \cite{kearsley1986asymmetric}, who showed theoretically that the symmetric solution $\lambda_1=\lambda_2$ may lose stability and bifurcate into an asymmetric state with $\lambda_1\neq\lambda_2$. 
However, a subsequent reanalysis showed that the loads attained in Treloar's experiments were below the predicted critical load and therefore did not provide direct experimental evidence of the bifurcation \cite{batra2005}.

Batra et al.\ \cite{batra2005} subsequently repeated the experiment using a square natural-rubber membrane subjected to equal biaxial dead loads.
For their material parameters, the bifurcation was predicted at $\lambda_1=\lambda_2=3.106$ and a critical dead load of $23.12\,\mathrm{N}$ in each direction.
At slightly larger loads of $23.3\,\mathrm{N}$, an initially square region of the membrane deformed into a rectangle.
Batra et al.\ interpret this experiment as experimental confirmation of Kearsley's prediction, while at the same time arguing that Treloar's original experiments were performed below the predicted critical load and therefore did not themselves establish the bifurcation.

The experimental realization nevertheless remains delicate because the idealized problem presupposes equal dead loads and a sufficiently homogeneous and isotropic specimen.
Small asymmetries in the loading or material response may favour one of the two symmetry-related asymmetric branches and thereby obscure the identification of a sharp bifurcation point.
Indeed, unequal stretches observed in Treloar's experiments had originally been attributed to material inhomogeneities \cite{batra2005}.
These considerations help explain why the Treloar--Kearsley bifurcation is substantially more difficult to identify experimentally than in the corresponding idealized boundary-value problem.

While there are certainly good arguments for requiring a constitutive law to exclude bifurcations under purely symmetrical stresses, it should be noted that it is still debatable whether such a requirement is \emph{necessary} in general nonlinear hyperelasticity. 
Although stability conditions generally provide some immediate advantages for analytical and numerical computations by avoiding problems of non-uniqueness or a loss of invertibility, such an \enquote{argument from convenience} seems inappropriate for the categorical \textit{a priori} exclusion of a phenomenon from a general class of models.
A complementary question is which of several homogeneous equilibria is energetically preferred or stable under the prescribed dead loading.
For the Mooney--Rivlin sheet, MacSithigh \cite{macsithigh1986energy} studied this question from a potential-energy minimization viewpoint, while related analyses of bifurcation and stability under dead-load tractions were given by Ball and Schaeffer \cite{ballSchaeffer1983}, Chen \cite{chen1987stability}, Ogden \cite{ogden1987stability}, and Tarantino \cite{tarantino2006asymmetric}.
These works further emphasize the distinction between the existence of an asymmetric equilibrium and its energetic or stability-based selection.

However, even an initially isotropic rubber may develop deformation-induced anisotropy at large stretches as the polymer network becomes increasingly oriented; see, e.g.\ the argument by Wang et al.\ \cite[p.~23]{wang2025statistical}:
\enquote{This section is devoted to a novel orientation-induced instability of polymer networks, characterized by a phase transition-like reconfiguration of the chain orientation. As deformation increases, polymer chains increasingly align with the primary stretched direction, reducing their density in orthogonal directions. Consequently, the stresses in non-primary stretched directions may decrease if the loss in chain density outweighs the gain in chain force. This effect becomes particularly critical in equal biaxial stretching, where large deformation leads to an unstable mechanical state: any small deviation between the two principal stretches, which is inevitable in practical settings, can trigger a sudden reorientation of the chains, thereby disrupting the isotropic response and inducing mechanical instability.}
%
%
%
%%%%%%%%%%%%%%%%%%%%%%%%%%%%%%%%%%%%%%%%%%%%%%%%%%%%%%%
\subsection{Philosophical discussion pertaining to the TK-bifurcation}\label{sec:philosophical}
The exclusion of bifurcations can of course also be motivated by more fundamental arguments, based either on experimental observations or on deductions from established laws of nature. 
Most importantly, the occurrence of a non-symmetric deformation state under perfectly symmetric conditions seems to violate a number of basic principles for an idealized model in solid mechanics, and it seems \emph{intuitive} that such a phenomenon should not be considered \emph{reasonable} behaviour for a purely elastic and perfectly isotropic body. 
Here, in order to challenge this intuition (by appealing to \textit{advocatus diaboli}), we will more explicitly state some of the underlying arguments for the \textit{a priori} exclusion of bifurcations and, at the same time, try to refute them.

First and foremost, the occurrence of bifurcations might be considered \enquote{an effect without cause} in violation of the \emph{principium rationis sufficientis} \cite{leibniz1710essais}. While there does seem to be no plausible \emph{cause} for a non-symmetric deformation if the conditions under which it occurs are symmetric, it should be noted that this occurrence in itself is not strictly an \emph{effect}; in fact, the mathematical model of elasticity in itself is completely agnostic with respect to causal relationships.
In particular, the non-uniqueness of deformations corresponding to given stresses does not immediately imply that a non-symmetric (or another non-standard) state actually occurs under perfectly symmetric traction boundary conditions.\footnote{Hoger \cite{hoger1991dead} holds a different view:
    \enquote{To prescribe the Piola-Kirchhoff stress vector [the engineering stress $\TBiot$] on the undeformed boundary is to impose a mathematical condition that may be associated with more than one physical situation.
    Therefore, it is essential to interpret each solution of a dead load traction boundary value problem by calculating the applied (Cauchy) traction field on the deformed surface in order to determine the physical situation to which the solution corresponds.
    When the multiple solutions of the examples of biaxial stretching and the deformation of a cube are interpreted in this way, it is easy to see that each solution represents a distinct set of [Cauchy] tractions on the deformed body in addition to a distinct deformed body geometry.
    That is, the different solutions correspond to different physical situations.}}
Of course, a model exhibiting bifurcations would predict that along a prescribed load path, any slight break of symmetry (the cause) would lead to an asymmetrical deformation amplifying that deviation (the effect), but such behaviour is well known in fundamental mechanics, from the inverted pendulum to the formation of stars from gaseous clouds, and should not be considered unreasonable \textit{a priori}.
	
Moreover, if the principle of sufficient reason is understood not within the context of physical causality, but in its epistemic variant (i.e.~demanding that any obtainable \emph{knowledge} must be based on a fundamental \emph{reason} \cite{leibniz1714,leibniz1720lehr}), then the claim that symmetric conditions \emph{must} correspond to a symmetric deformation is the one that would require an underlying reason, while its negation (i.e.~the \emph{possibility} that this principle does not hold categorically) would be the default position. However, while general principles of symmetry are commonly encountered in mechanics, it is at least not obvious a priori that non-symmetric and symmetric states cannot coexist in equilibrium, and such an axiom would exceed any principle of symmetry currently assumed in the physical sciences.

From a purely experimental point of view, it is similarly difficult to determine whether perfectly symmetric dead loads can genuinely support an asymmetric deformation, since the experimental setup must allow a spontaneous loss of symmetry without introducing significant symmetry-breaking or symmetry-restoring effects through the loading device or constraints.
Furthermore, even observing such a deformation would raise the question whether the behaviour is truly \emph{elastic} or whether, for example, minute plastic, viscoelastic or anisotropic effects already occur at the large deformations required to induce a bifurcation; even Treloar's well-known experiments on vulcanized rubber \cite{treloar1973elasticity,jones1975} showed clear hysteresis effects.
	
Finally, one might therefore argue that the bifurcation effect simply violates the notion of \emph{idealized} elasticity, in which case any material model exhibiting such a behaviour would simply be considered \emph{non-ideal} and, as such, unsuited for a \emph{purely elastic} material model. While this distinction seems merely semantic, it should indeed be considered an important question whether a property is inherent to ideally elastic bodies by necessity or whether certain real-world materials might coincidentally possess it \emph{in deviation from} purely elastic behaviour. Separating ideal elasticity from various other types of solids has been historically important \cite{truesdell1956} and allows for a more precise classification of effects, be they plastic, viscoelastic or rheological, by explicitly contrasting them with the expected behaviour of a purely elastic solid.\footnote{Cf.~Hencky \cite{Hencky1928,agn_neff2014axiomatic}: \emph{\enquote{Like so many mathematical and geometric concepts, it is a useful ideal, because once its deducible properties are known it can be used as a comparative rule for assessing the actual elastic behaviour of physical bodies.}}}
	
However, even the most highly idealized notions of (finite-strain) elasticity cannot postulate that symmetric conditions can only correspond to symmetric deformations.
Perhaps most prominently, the phenomenon of \emph{buckling} is generally non-symmetric and occurs (and is sustained) under highly symmetric conditions.
The same distinction appears in surface instabilities of a homogeneously compressed half-space, where a homogeneous deformation may lose stability to a spatially non-homogeneous wrinkling mode at the classical Biot point, while creasing represents a related nonlinear surface instability; cf.\ \cite{Ogden83,bigoni2012nonlinear}.
These instabilities are therefore qualitatively different from the Treloar--Kearsley problem, where both the radial and asymmetric competing states remain homogeneous.
It is worth noting that while from \emph{experience} buckling is \emph{obviously} an important part of how an elastic body behaves, it would be extremely difficult to argue for its existence purely a priori; any practitioner of mechanics should question whether they would have expected such a complex inhomogeneous deformation occurring under such simple prescribed conditions without ever having observed it in nature first. A completely rationalistic view of solid mechanics therefore seems to be inappropriate even for \emph{ideal} elasticity.%
	
It remains to be noted that the above considerations by no means demonstrate that an elastic model \emph{should} exhibit the Treloar--Kearsley instability. 
Although Batra et al.\ \cite{batra2005} report experimental confirmation of the Treloar--Kearsley bifurcation, the experimental interpretation remains delicate for the reasons discussed above, particularly because the idealized model assumes perfect isotropy, homogeneity and equal dead loading.
Unlike classical buckling, there is moreover no generally accepted material-level argument requiring every idealized isotropic elastic material to exhibit the TK phenomenon.\footnote{Classical buckling may already be detected through a linearized eigenvalue problem about a pre-stressed state, whereas its finite-amplitude post-bifurcation response requires geometric nonlinearity.}
Many hyperelastic models do, from the outset, exclude the bifurcation phenomenon, and in the absence of any arguments \emph{for} its existence, these models should clearly not be disregarded and, assuming equivalence with respect to all other modelled aspects, even be preferred for their advantages in analysis and numerics.
%
%
%
%%%%%%%%%%%%%%%%%%%%%%%%%%%%%%%%%%%%%%%%%%%%%%%%%%%%%%%
\section{Energy model analysis in principal invariants - TK-bifurcation criteria}
\label{sec:energyModelAnalysis}

Starting from the isotropic elastic energy function $W(F)=g(\lambda_1,\lambda_2,\lambda_3)$, we consider homogeneous incompressible deformations with principal stretches
\begin{equation}
    \lambda_1=x\,,\qquad \lambda_2=y\,,\qquad \lambda_3=\frac{1}{x\.y}\,,\qquad x,y>0\,.
\end{equation}
An incompressible isotropic strain energy is often written in terms of the corresponding principal invariants of $C=F^TF$
\begin{equation}
    I_1(x,y)=x^2+y^2+\frac{1}{x^2y^2}\,,
    \quad \qquad
    I_2(x,y)=\frac{1}{x^2}+\frac{1}{y^2}+x^2y^2\,.
\end{equation}
Unless explicitly stated otherwise, we assume that the strain energy density
$W=W(I_1,I_2)$ satisfies the weak empirical inequalities of Moon and Truesdell \cite{truesdell1975inequalities,agn_thiel2019empirical}
\begin{equation}
    W_{,1}(I_1,I_2)\geq0\,,
    \qquad
    W_{,2}(I_1,I_2)\geq0\,,
    \qquad
    W_{,1}(I_1,I_2)+W_{,2}(I_1,I_2)>0
\end{equation}
for all admissible invariant pairs $(I_1,I_2)$ generated by positive incompressible principal stretches.
The third condition should not be understood as an additional independent empirical inequality, but merely as a compact way of excluding the simultaneous vanishing of $W_{,1}$ and $W_{,2}$.
At the reference configuration, the same combination determines the infinitesimal shear modulus $\mu=2\.(W_{,1}(3,3)+W_{,2}(3,3))>0$.
We introduce the reduced energy
\begin{equation}
    \gred(x,y)\colonequals W\bigl(I_1(x,y),I_2(x,y)\bigr)\,.
    \label{eq:gred_general}
\end{equation}
By isotropy, the reduced energy is symmetric with respect to the two in-plane stretches, i.e. $\gred(x,y)=\gred(y,x)$.
Furthermore, replacing $y$ by $\frac{1}{x\.y}$ merely exchanges the second and third principal stretches.
Consequently,
\begin{equation}
    \gred(x,y)=\gred\biggl(x,\frac{1}{x\.y}\biggr)\,.
    \label{eq:gred_incompressibility_symmetry}
\end{equation}
Vice versa, if a given function $\gred\col(0,\infty)^2\to\R$ satisfies $\gred(x,y)=\gred(y,x)$ and \eqref{eq:gred_incompressibility_symmetry}, then $\gred$ is of the form \eqref{eq:gred_general} for some energy $W$.

%
%
%
%%%%%%%%%%%%%%%%%%%%%%%%%%%%%%%%%%%%%%%%%%%%%%%%%%%%%%%
\subsection{The equal-load equation and local TK-degeneracy}
\label{sec:TKBifurcationCondition}

Under the plane-stress normalization $t_3^{\rm ps}=0$, the two in-plane principal Biot stresses are given by
\begin{equation}
    \tBiot^{\rm red}(x,y)
    \colonequals\matr{t_1^{\rm ps}(x,y)\\t_2^{\rm ps}(x,y)}
    =\D\gred(x,y)\,.
    \label{eq:TBiot}
\end{equation}
For the convenience of the reader, a derivation of \eqref{eq:TBiot} and its relation to the full extrinsic Biot-stress tensor for incompressible materials is given in Appendix \ref{app:planeStressBiot}.
The Treloar--Kearsley problem concerns a homogeneous equilibrium under equal in-plane dead loads, i.e.\
\begin{equation}
    \tBiot^{\rm red}(x,y)
    =\alpha(x,y)\matr{1\\1},
    \label{eq:equalDeadLoads}
\end{equation}
where $\alpha(x,y)$ denotes the common dead load\footnote{In the non-radial context \cite{ciambella2026stable} it is interesting to consider the \emph{stretch sensitivities} $\frac{\dx}{\intd\alpha}$ and $\frac{\dy}{\intd\alpha}$ by computing the derivative of the principal stretches with respect to the applied dead loads \eqref{eq:equalDeadLoads}.} corresponding to the equilibrium state $(x,y)$.
The symmetry of $\gred$ implies that the radial, or equibiaxial, branch $x=y=s$ always satisfies
\begin{equation}
    \alpha(s)\colonequals t_1^{\rm ps}(s,s)
    =\D\gred_1(s,s)
    =\D\gred_2(s,s)
    =t_2^{\rm ps}(s,s)\,.
    \label{eq:radialLoad}
\end{equation}
In order to investigate asymmetric solutions under equal dead loads, the load parameter $\alpha$ can first be eliminated by subtracting the two equilibrium equations.
Thus, every equal-load equilibrium necessarily satisfies
\begin{equation}
    \Phi(x,y)
    \colonequals\D\gred_1(x,y)-\D\gred_2(x,y)
    =\alpha(x,y)-\alpha(x,y)=0\,.
    \label{eq:TKPhi}
\end{equation}
For the general invariant representation \eqref{eq:gred_general}, direct calculation yields
\begin{equation}
    \D\gred (x,y)=\matr{W_{,1}(I_1,I_2)\left(2\.x-\frac{2}{x^3\.y^2}\right)+W_{,2}(I_1,I_2)\left(2\.x\.y^2-\frac{2}{x^3}\right)\\
    W_{,1}(I_1,I_2)\left(2\.y-\frac{2}{x^2\.y^3}\right)+W_{,2}(I_1,I_2)\left(2\.x^2\.y-\frac{2}{y^3}\right)}
\end{equation}
and thus
\begin{align}
    \Phi(x,y)&=W_{,1}(I_1,I_2)\left(2\.x-\frac{2}{x^3\.y^2}-2\.y+\frac{2}{x^2\.y^3}\right)
    +W_{,2}(I_1,I_2)\left(2\.x\.y^2-\frac{2}{x^3}-2\.x^2\.y+\frac{2}{y^3}\right)\notag\\
    &=2\.W_{,1}(I_1,I_2)\left(1+\frac{1}{x^3\.y^3}\right)(x-y)
    +2\.W_{,2}(I_1,I_2)\.\frac{x^4\.y^5-x^5\.y^4+x^3-y^3}{x^3\.y^3}\notag\\
    &=2\.\frac{x-y}{x^3\.y^3}\left[W_{,1}(I_1,I_2)\left(x^3\.y^3+1\right)+W_{,2}(I_1,I_2)\left(x^2+x\.y+y^2-x^4\.y^4\right)\right].
    \label{eq:TKfactorization}
\end{align}
The factor $x-y$ reflects the symmetry of the problem and shows that the radial solution $x=y$ satisfies \eqref{eq:TKPhi} identically.
Consequently, asymmetric equal-load solutions with $x\neq y$ have to satisfy
\begin{equation}
    W_{,1}(I_1,I_2)\left(x^3y^3+1\right)+W_{,2}(I_1,I_2)\left(x^2+xy+y^2-x^4y^4\right)=0\,.
    \label{eq:TKasymmetric}
\end{equation}
Equation \eqref{eq:TKasymmetric} was first found by Kearsley \cite[eq.(2.8)]{kearsley1986asymmetric}.
Since a non-trivial branch approaching the radial state has $x-y\neq0$ away from the bifurcation point, the factor \eqref{eq:TKasymmetric} must vanish along that branch.
By continuity, its limit at the radial bifurcation state must therefore also vanish.
A non-trivial branch can bifurcate from the radial solution at $x=y=s$ only if
\begin{equation}
    W_{,1}\left(2\.s^2+\frac{1}{s^4},\frac{2}{s^2}+s^4\right)\left(s^6+1\right)
    + W_{,2}\left(2\.s^2+\frac{1}{s^4},\frac{2}{s^2}+s^4\right)\left(3\.s^2-s^8\right)
    =0\,.
    \label{eq:TKradialCondition}
\end{equation}
Equation \eqref{eq:TKradialCondition} will serve as the basic necessary local TK-degeneracy condition for the invariant-based energies considered below.

Whenever $W_{,2}\neq0$ along the radial branch, we may equivalently introduce the quotient
\begin{equation}
    c(s)\colonequals
    \frac{W_{,1}\left(2\.s^2+\frac{1}{s^4},\frac{2}{s^2}+s^4\right)}{W_{,2}\left(2\.s^2+\frac{1}{s^4},\frac{2}{s^2}+s^4\right)}\,.
    \label{eq:TKQuotient}
\end{equation}
Thus, a necessary local condition for an asymmetric TK-branch to emerge from the radial state is
\begin{equation}
    c(s)=\frac{s^8-3s^2}{s^6+1}
    =s^2-\frac{4\.s^2}{s^6+1}
    \equalscolon q(s)\,.
    \label{eq:TKCondition}
\end{equation}
We refer to $c(s)=q(s)$ as the \emph{local radial TK-degeneracy condition}.
It describes the loss of stiffness of the radial solution with respect to symmetry-breaking perturbations, but does not by itself guarantee the existence of an asymmetric equal-load branch.
Hence, we can exclude a radial Treloar--Kearsley bifurcation for any $s>1$ by requiring that $c(s)$ from \eqref{eq:TKQuotient} does not equal the right-hand side of \eqref{eq:TKCondition}.
At the reference configuration, the infinitesimal shear modulus is given by $\mu=2\left[W_{,1}(3,3)+W_{,2}(3,3)\right]$.
Thus, assuming $\mu>0$ and $W_{,2}(3,3)>0$, we obtain
\begin{equation}
    c(1)-q(1)=c(1)+1=\frac{W_{,1}(3,3)+W_{,2}(3,3)}{W_{,2}(3,3)}
    =\frac{\mu}{2\.W_{,2}(3,3)}>0
\end{equation}
at the reference configuration.
If $c$ is continuous for $s\geq1$, it cannot pass from $c(s)>q(s)$ to $c(s)<q(s)$ without first satisfying $c(s)=q(s)$.
Consequently, assuming that $W_{,2}>0$ and that $c(s)$ is continuous along the entire radial tensile branch, the absence of a local radial TK-degeneracy is equivalent to
\begin{equation}
    c(s)>q(s)=\frac{s^8-3s^2}{s^6+1}\qquad\forall\;s>1\,.
    \label{eq:TKNoBifurcation}
\end{equation}
In particular, \eqref{eq:TKNoBifurcation} is a sufficient condition for excluding an actual Treloar--Kearsley bifurcation.
As an intermediate first result, we notice that
\begin{equation}
    q(s)=\frac{s^8-3s^2}{s^6+1}
    =s^2-\frac{4s^2}{s^6+1}
    <s^2\,,
\end{equation}
and thus the stronger condition $c(s)\geq s^2$ is sufficient to exclude local radial TK-degeneracy.

%
%
%
%%%%%%%%%%%%%%%%%%%%%%%%%%%%%%%%%%%%%%%%%%%%%%%%%%%%%%%
\subsection{Local TK-degeneracy and global convexity}\label{sec:TKcondition}

The same local bifurcation condition can be expressed in terms of the Hessian of the reduced energy $\D^2 \gred$.
Indeed, since the Biot stress is the gradient of $\gred$, its Jacobian is $\D\tBiot^{\rm red}(x,y)=\D^2\gred(x,y)$.
For the general invariant representation, the Hessian may be written compactly as
\begin{align}
    \D^2\gred(x,y)
    =\ & W_{,11}\,\D I_1\otimes\D I_1
    + W_{,12}\left(\D I_1\otimes\D I_2+\D I_2\otimes\D I_1\right)
    + W_{,22}\,\D I_2\otimes\D I_2\notag
    + W_{,1}\,\D^2 I_1
    + W_{,2}\,\D^2 I_2\,,
    \label{eq:gredHessianGeneral}
\end{align}
with
\begin{align}
    \D I_1(x,y)&=\matr{2\.x-\frac{2}{x^3\.y^2}\\ 2\.y-\frac{2}{x^2\.y^3}},&
    \D I_2(x,y)&=\matr{2\.x\.y^2-\frac{2}{x^3}\\ 2\.x^2\.y-\frac{2}{y^3}},\\
    \D^2I_1(x,y)&=\matr{2+\frac{6}{x^4\.y^2} & \frac{4}{x^3\.y^3}\\ \frac{4}{x^3\.y^3} & 2+\frac{6}{x^2\.y^4}},&
    \D^2I_2(x,y)&=\matr{2\.y^2+\frac{6}{x^4} & 4\.x\.y\\ 4\.x\.y & 2\.x^2+\frac{6}{y^4}}.\notag
\end{align}
At a radial state $x=y=s$, symmetry implies\footnote{Due to the symmetry $\gred(x,y)=\gred(y,x)$, in the non-radial state, we have \begin{equation*}
    \D^2\gred(x,y)
    =\matr{a(x,y) & b(x,y)\\b(x,y) & a(y,x)},
    \qquad\text{with}\qquad
    a(x,y)\colonequals \D^2\gred_{11}(x,y)=\D^2\gred_{22}(y,x)\,,
    \qquad b(x,y)\colonequals \D^2\gred_{12}(x,y)\,.
    \end{equation*}}
\begin{equation}
    \D^2\gred(s,s)
    =\matr{a(s) & b(s)\\b(s) & a(s)},
    \qquad\text{with}\qquad
    a(s)\colonequals \D^2\gred_{11}(s,s)\,,
    \qquad b(s)\colonequals \D^2\gred_{12}(s,s)\,.
\end{equation}
We have $\det\D^2\gred(s,s)=a(s)^2-b(s)^2=\bigl(a(s)+b(s)\bigr)\bigl(a(s)-b(s)\bigr)$ and thus we have the two eigenvalues 
\begin{equation}
    \omega_{\rm rad}(s)=a(s)+b(s)\,,
    \qquad\omega_{\rm TK}(s)=a(s)-b(s)
    \label{eq:HessianEigenvalues}
\end{equation}
and the corresponding eigenvectors are the \textbf{radial mode} $(1,1)$ and the \textbf{symmetry-breaking mode} $(1,-1)$.
The symmetry-breaking eigenvalue $\omega_{\rm TK}$ can be related directly to the equal-load condition introduced above.
To this end, recall the function
\begin{equation}
    \Phi(x,y)=\D\gred_1(x,y)-\D\gred_2(x,y)\,.
\end{equation}
Since $\Phi(s,s)=0$ in an equal-load equilibrium, we may consider the variation of $\Phi$ away from the radial branch in the $x$-direction while keeping $y=s$ fixed. We obtain
\begin{align}
    \left.\frac{\partial \Phi}{\partial x}(x,y)\right|_{x=y=s}
    &=\left[\D^2\gred_{11}(x,y)-\D^2\gred_{21}(x,y)\right]_{x=y=s}\notag\\
    &=\D^2\gred_{11}(s,s)-\D^2\gred_{12}(s,s)
    =a(s)-b(s)
    =\omega_{\rm TK}(s)\,.
    \label{eq:TKlambdaDerivative}
\end{align}
Note that this derivative is taken only in the $x$-direction.
The directional derivative in the symmetry-breaking direction $(1,-1)$ is $   \D\Phi(s,s).\matr{1\\-1}=2\,\omega_{\rm TK}(s)$.
Equivalently, this derivative can be expressed as
\begin{equation}
    \omega_{\rm TK}(s)
    =\left.\frac{\partial \Phi}{\partial x}(x,y)\right|_{x=y=s}
    =\lim_{x\to s}\frac{\Phi(x,s)-\Phi(s,s)}{x-s}
    =\lim_{x\to s}\frac{\D\gred_1(x,s)-\D\gred_2(x,s)-0}{x-s}\,.
    \label{eq:TKlambdaLimit}
\end{equation}
Since $\Phi(x,y)$ admits the factorization $(x-y)$ obtained in \eqref{eq:TKfactorization}, the quotient by $x-y$ has a continuous extension to the radial branch.
Consequently,
\begin{align}
    \omega_{\rm TK}(s)
    = \left.\frac{\Phi(x,y)}{x-y}\right|_{x=y=s}\!\!\!\!\!
    =\frac{2}{s^6} \left[W_{,1}\biggl(2s^2+\frac{1}{s^4},\frac{2}{s^2}+s^4\biggr)(s^6+1)+W_{,2}\biggl(2s^2+\frac{1}{s^4},\frac{2}{s^2}+s^4\biggr)(3s^2-s^8)\right].
    \label{eq:TKlambda}
\end{align}
Thus, $\omega_{\rm TK}(s)=0$ is precisely the local symmetry-breaking condition \eqref{eq:TKradialCondition}.
In particular, the vanishing of $\omega_{\rm TK}$ corresponds to a loss of stiffness in the direction $(1,-1)$, i.e.\ in the direction which increases one in-plane stretch while decreasing the other.
We emphasize that $\omega_{\rm TK}(s)=0$ is not sufficient to ensure the occurrence of a TK-bifurcation branch, i.e.\ $\Phi(x,y)=0$ for some $x\neq y$, see Appendix \ref{app:marginalTK2}.

Moreover, combining \eqref{eq:TKlambda} with the definition of $c(s)$ yields
\begin{equation}
    \omega_{\rm TK}(s)
    =\frac{2\.W_{,2}(I_1(s),I_2(s))(s^6+1)}{s^6}\left[c(s)-q(s)\right].
    \label{eq:TKlambdaC}
\end{equation}
Hence, whenever $W_{,2}>0$ along the radial tensile branch, the sign of $c(s)-q(s)$ coincides with the sign of the symmetry-breaking eigenvalue $\omega_{\rm TK}(s)$.

The radial eigenvalue $\omega_{\rm rad}$ has an analogous interpretation in terms of the load-stretch relation along the equibiaxial branch.
Recall that
\begin{equation}
    \alpha(s) \coloneq \D\gred_1(s,s)=\D\gred_2(s,s)\,.
\end{equation}
Differentiating $\alpha(s)=\D\gred_1(s,s)$ yields
\begin{align}
    \alpha'(s)
    =\D^2\gred_{11}(s,s)
    +\D^2\gred_{12}(s,s)
    =a(s)+b(s)
    =\omega_{\rm rad}(s)\,.
    \label{eq:radialEigenvalue}
\end{align}
Hence $\omega_{\rm rad}$ measures the incremental stiffness along the equibiaxial branch $(1,1)$, whereas $\omega_{\rm TK}$ measures the incremental stiffness in the symmetry-breaking direction $(1,-1)$.
Consequently, the determinant of the Hessian on the radial branch factorizes as
\begin{equation}
    \det \D^2\gred(s,s)
    =\omega_{\rm rad}(s)\,\omega_{\rm TK}(s)
    =\alpha'(s)\,\omega_{\rm TK}(s)\,.
    \label{eq:detFactorization}
\end{equation}
If $\det\D^2\gred(s,s)=\det\D\tBiot^{\rm red}(s,s)\neq0$, then the stress-stretch mapping is locally invertible by the inverse function theorem, and thus no local bifurcation can occur at $(s,s)$.
However, the condition $\det\D^2\gred(s,s)=0$ alone does not identify a Treloar--Kearsley bifurcation, since the determinant can vanish either through $\omega_{\rm TK}=0$ or through $\omega_{\rm rad}=0$.
The former corresponds to the symmetry-breaking mode and gives the local TK-degeneracy condition, whereas the latter corresponds to a degeneracy of the radial load-stretch relation.
Provided that $\alpha'(s)\neq0$, the two criteria are equivalent,
\begin{equation}
    \omega_{\rm TK}(s)=0
    \qquad\iff\qquad
    \det\D^2\gred(s,s)=0\,.
    \label{eq:TKdetEquivalent}
\end{equation}
Finally, strict convexity of $\gred$ provides a stronger global condition excluding any Treloar--Kearsley bifurcation altogether.
If $\D^2\gred(x,y)\in\Sym^{++}(2)$ for all $x,y\in\Rp$, then $\D\gred = \tBiot^{\rm red}$ is strictly monotone and therefore injective, so a prescribed pair of dead loads can correspond to at most one homogeneous deformation.
In two dimensions, positive definiteness may be checked, either by
\begin{align}
    \D^2\gred_{11}(x,y)>0
    \qquad&\text{and}\qquad
    \det\D^2\gred(x,y)>0\,,\label{eq:posDefinitCond1}\\
    \text{alternatively}\qquad
    \tr\bigl[\D^2\gred(x,y)\bigr]>0
    \qquad&\text{and}\qquad
    \det\D^2\gred(x,y)>0\,.\label{eq:posDefinitCond2}
\end{align}
These conditions ensure that both eigenvalues $\omega_{\rm TK}(s)$ and $\omega_{\rm rad}(s)$ are positive on the radial branch $x=y=s$.
Positive definiteness of $\D^2\gred$ throughout $\Rp^2$ is a sufficient differential condition for the strict convexity of $\gred$.
While invertibility of the stress-stretch mapping in \eqref{eq:TBiot} is well-defined also in the context of incompressibility, convexity of $\gred$ in terms of $(\lambda_1,\lambda_2)$ is a meaningful property of the selected reduced plane-stress parametrization, but it is not invariant under a change of strain variables.
In terms of the principal stretches, we consider
\begin{align}
	\gredtilde(\log \lambda_1,\log \lambda_2)\colonequals \gred\bigl(e^{\log \lambda_1},e^{\log \lambda_2}\bigr)=g\bigl(e^{\log \lambda_1},e^{\log \lambda_2},e^{-(\log \lambda_1+\log \lambda_2)}\bigr)
\end{align}
and check the monotonicity conditions for $\tBiot^{\rm red}$, now in terms of the logarithmic stretches $\xi_1=\log\lambda_1$ and $\xi_2=\log\lambda_2$. Thus we define the Biot-stress mapping in logarithmic stretches by
\begin{equation}
    \widetilde t^{\,\rm ps}_{\rm Biot}(\xi_1,\xi_2)
    \colonequals\tBiot^{\rm red}\bigl(e^{\xi_1},e^{\xi_2}\bigr)\,.
\end{equation}
and consider the strict monotonicity condition
\begin{equation}
    \iprod{\widetilde t^{\,\rm ps}_{\rm Biot}(\log\lambda_1,\log\lambda_2)-\widetilde t^{\,\rm ps}_{\rm Biot}(\log\lambdabar_1,\log\lambdabar_2),
    \matr{\log\lambda_1-\log\lambdabar_1\\\log\lambda_2-\log\lambdabar_2}}>0
\end{equation}
for all distinct stretch states $(\lambda_1,\lambda_2)\neq(\lambdabar_1,\lambdabar_2)$.
Using the plane-stress identity $\tBiot^{\rm red}=\D_{(\lambda_1,\lambda_2)}\gred$, the chain rule gives
\begin{equation}
    \D_{(\xi_1,\xi_2)}\widetilde t^{\,\rm ps}_{\rm Biot}
    =
    \D^2_{(\lambda_1,\lambda_2)}\gred(\lambda_1,\lambda_2)\diag(\lambda_1,\lambda_2)\,.
\end{equation}
A sufficient differential condition for the preceding strict monotonicity is
\begin{align}
	\label{110}
    \sym\D_{(\xi_1,\xi_2)}\widetilde t^{\,\rm ps}_{\rm Biot}
    =
    \sym\left[\D^2_{(\lambda_1,\lambda_2)}\gred(\lambda_1,\lambda_2)\diag(\lambda_1,\lambda_2)\right]\in\Symp(2)\,.
\end{align}
This is a monotonicity condition for the Biot-stress map expressed as a function of the logarithmic stretches, but the Biot stress is not energetically conjugate to the logarithmic strain.
The conjugate stress measure is the Kirchhoff stress $\tau=\D_{\log U}\Wtilde(\log U)$.
A sufficient differential condition for strict monotonicity of the Kirchhoff stress with respect to the logarithmic strain, i.e.\ for the strict form of Hill's inequality \cite{Ogden83,Hill68,hill1968constitutiveb,hill1970,agn_wollner2026concurrent,agn_ghiba2026polyconvexity,baaser2026hyperelastic}, is
$\D^2_{(\log\lambda_1,\log\lambda_2)}\gredtilde(\log\lambda_1,\log\lambda_2)\in\Symp(2)$ used in Abaqus$^{\textnormal{TM}}$ as (finite-path Drucker) stability check along the primary deformation modes. 
This condition is related to true-stress--true-strain monotonicity (TSTS-M$^{++}$)
\cite{agn_voss2026monotonicity,agn_wollner2026concurrent}.
The former strict-monotonicity requirement implies injectivity of the Biot-stress mapping and therefore excludes asymmetric equal-load states globally \cite{anssari2023large,anssaribenam2021modelling,batra2005}.

Strict convexity of $\gred$ is therefore a sufficient global condition for excluding asymmetric equal-load states, but it is far from necessary.
In contrast, the local requirement $\omega_{\rm TK}(s)>0$ only controls the symmetry-breaking mode $(1,-1)^T$ along the radial branch and imposes no global convexity requirement on $\gred$.

%
%
%
%%%%%%%%%%%%%%%%%%%%%%%%%%%%%%%%%%%%%%%%%%%%%%%%%%%%%%%
\subsection{TK-bifurcation for energies depending only on $I_1$}\label{sec:onlyI1}
For $I_1$-only energies
\begin{equation}
    W(I_1,I_2)=f(I_1)\,,\qquad \gred(x,y)=f\biggl(x^2+y^2+\frac{1}{x^2y^2}\biggr)\,,
\end{equation}
we have $W_{,2}=0$, so the quotient $c(s)$ is not defined.
However, the full equal-load equation simplifies to
\begin{equation}
    \Phi(x,y)
    =2\.f'(I_1)\left(1+\frac{1}{x^3y^3}\right)(x-y)\,.
     \label{eq:I1EqualLoad}
\end{equation}
Thus, $f'>0$ excludes asymmetric equal-load states globally.
This conclusion is stronger than local TK-non-degeneracy and does not require convexity of $\gred$.
If, in addition, $f''\geq0$, then
\begin{equation}
    \D^2\gred=f''(I_1)\.\D I_1\otimes\D I_1+f'(I_1)\.\D^2I_1\,,
    \qquad
    \D^2 I_1(x,y)=\matr{2+\cfrac{6}{x^4y^2} & \cfrac{4}{x^3y^3}\\ \cfrac{4}{x^3y^3} & 2+\cfrac{6}{x^2y^4}}
\end{equation}
is positive definite.
Hence $\gred$ is strictly convex, which yields the still stronger global injectivity of the complete stress-stretch mapping $\tBiot^{\rm red}$.

\begin{figure}[h!]
    \centering
    \includegraphics[width=\textwidth]{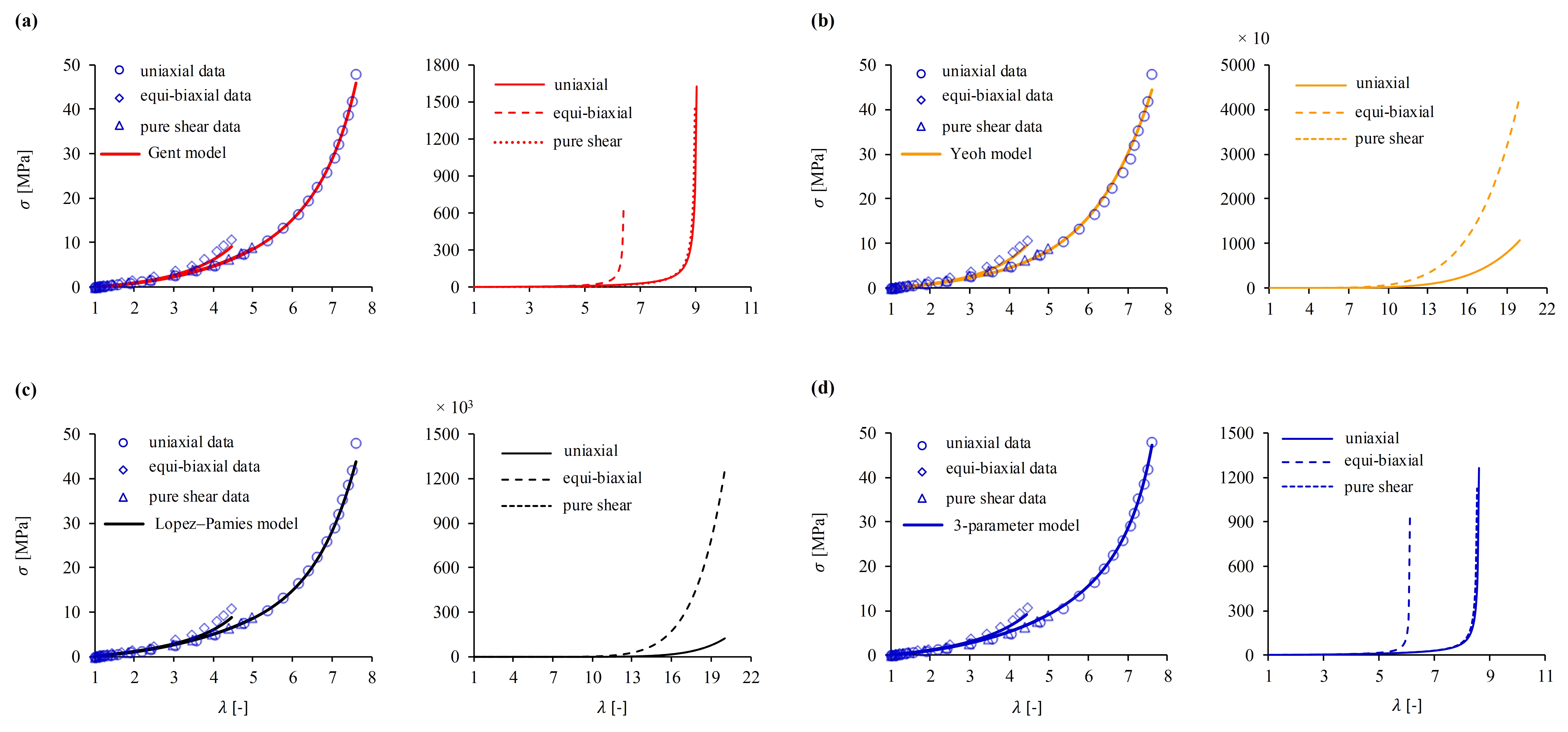}
    \caption{Fitting of assorted $I_1$-only models with the Treloar \cite{treloar1944stress} dataset for unfilled rubber vulcanizate specimens: (a) the Gent model \cite{gent1996new} with $\mu = 0.25$ MPa and $J_m = 80.13$ [-]; (b) Yeoh’s cubic model \cite{yeoh1990characterization} with $C_1 = 0.22$ MPa, $C_2 = -0.003$ MPa and $C_3 = 5.46 \times 10^{-5}$ MPa; (c) (the two-term) model by Lopez-Pamies \cite{lopezpamies2010new} with $\mu_1 = 0.27$ MPa, $\alpha_1 = 1.08$ [-], $\mu_2 = 0.00002$ MPa and $\alpha_2 = 4.40$ [-]; and (d) the three-parameter model by Anssari-Benam and Horgan \cite{anssaribenam2022three} with $\mu = 0.29$ MPa, $N = 24.96$ [-] and $n = 2.09$ [-]. 
    The panels on the right-hand side show the model predictions beyond the experimental range, demonstrating the monotonic increase of the Cauchy stress $\sigma$ with respect to the stretch $\lambda$.
    Note that the axis scales differ between the individual model predictions.}
    \label{Figure1}
\end{figure}

As illustrative examples, we undertook to fit the canonical multi-axial deformation dataset of Treloar \cite{treloar1944stress} with four different $I_1$-only models, including that of Gent \cite{gent1996new}, Yeoh’s cubic model \cite{yeoh1990characterization}, the model by Lopez-Pamies \cite{lopezpamies2010new} and the three-parameter model by Anssari-Benam and Horgan \cite{anssaribenam2022three}. 
The fitting results are shown in the plots of Figure~\ref{Figure1}. 
While all four models provide reasonable fits to the data, none predict a Treloar--Kearsley bifurcation, as can be readily verified from the strict form of the first empirical inequality.
The obtained model parameter values are provided in the Figure~legend. 
Thus, if the Treloar--Kearsley bifurcation were regarded as an indispensable purely elastic feature of an ideal isotropic soft solid, strictly increasing $I_1$-only models \cite{ABB_Model_1,ABB_Model_2} would necessarily be ruled out.
Conversely, the success of such models in describing many rubber-like materials may be viewed as an argument that the TK-instability should not be imposed as a universal constitutive requirement.

\subsubsection{The loss of monotonicity in $I_1$-only energies and non-radial zero-load states}

\begin{figure}[h!]
    \centering
    \includegraphics[width=\textwidth]{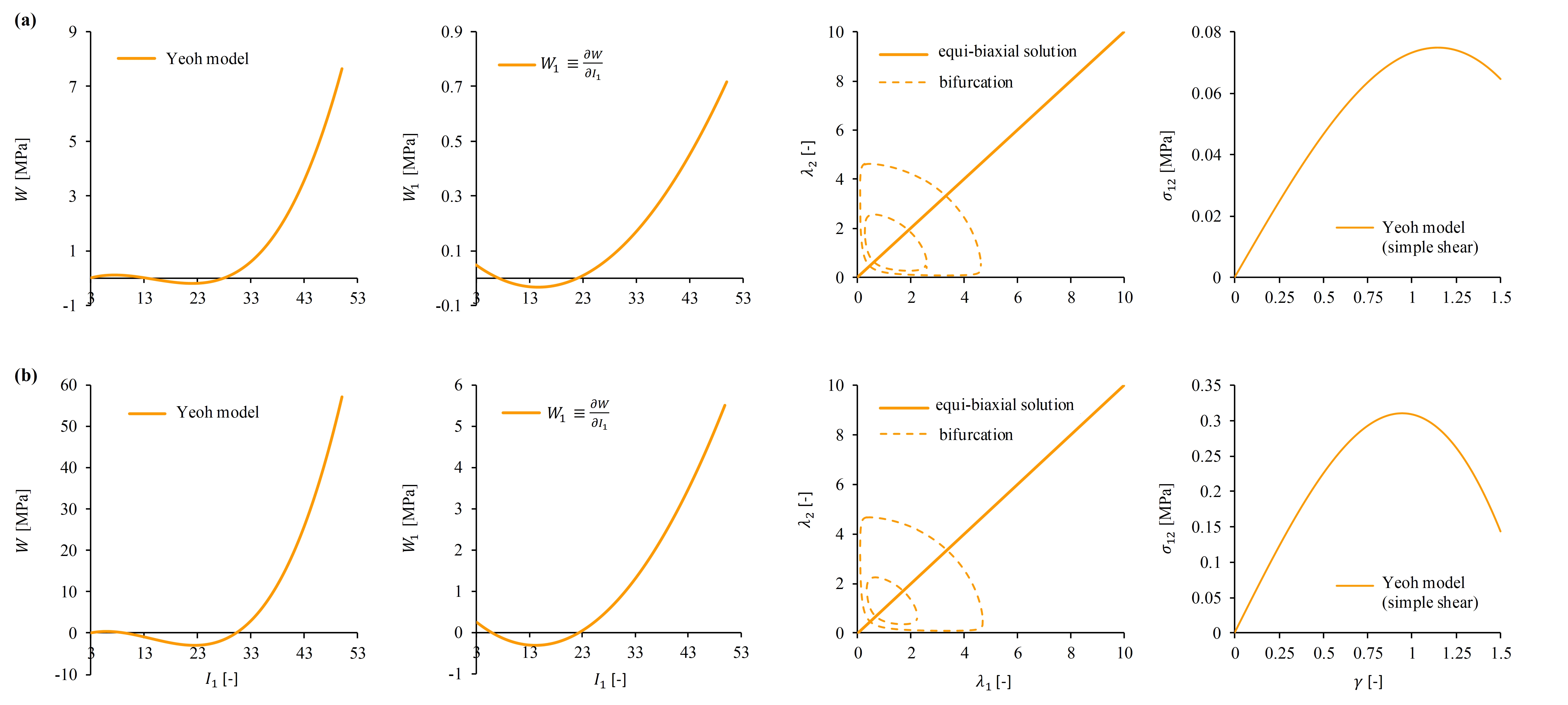}
    \caption{Correlation, for the selected Yeoh parameter sets, between roots of $W_{,1}(I_1)=0$ and the corresponding non-radial stress-free states.
    Panel (a) uses $C_1=0.05$ MPa, $C_2=-0.007$ MPa and $C_3=0.0002$ MPa (typical ``ultra-soft silicone gel''), while panel (b) uses $C_1=0.25$ MPa, $C_2=-0.05$ MPa and $C_3=0.0015$ MPa (typical ``natural rubber'').
    For panel (a), the two roots are $I_1\approx7.4018$ and $I_1\approx21.9315$ and for panel (b), the two roots are $I_1\approx5.8709$ and $I_1\approx22.3513$.
    These curves represent zero-load equilibria rather than positive-load TK-branches.
    The bottom panels show the corresponding simple-shear responses.
    For these parameter sets, the loss of monotonicity follows from the sign change of $\ddd{\sigma_{12}}{\gamma}=2\.W_{,1}+4\.\gamma^2\.W_{,11}$ \cite{agn_wollner2025search}.}
    \label{Figure2}
\end{figure}

For $I_1$-only models that are strictly increasing in $I_1$, Section~\ref{sec:onlyI1} shows that asymmetric equal-load states are excluded globally.
Moreover, under the additional assumption $f''\geq0$, $\gred$ is strictly convex on $\Rp^2$, as shown above.
However, if $W(I_1)$ fails to be strictly monotone in $I_1$, i.e.\ if
$W_{,1}(I_1)=0$ admits a solution $I_1=I_\ast$, then non-radial stress-free states may exist.
Indeed, for an $I_1$-only energy, we have $\D\gred(x,y)=f'(I_1(x,y))\.\D I_1(x,y)$, so every admissible state satisfying $f'(I_\ast)=0$ is a zero-load equilibrium.
These states are asymmetric equal-load states, but they are not classical Treloar--Kearsley branches under positive dead loading.
They are excluded by the strict form of the first empirical inequality, $W_{,1}>0$.
An illustrative example using Yeoh's cubic model is shown in Figure~\ref{Figure2}.
For the selected parameter sets, the roots of $W_{,1}(I_1)=0$ therefore generate complete level curves of non-radial zero-load equilibria.

For these selected parameter sets, the Cauchy shear-stress response $\sigma_{12}(\gamma)=2\.\gamma\,W_{,1}(3+\gamma^2)$ is also non-monotone, see the rightmost panels of Figure~\ref{Figure2}.
For simple shear deformation \cite{agn_thiel2018shear}, the components of the true (Cauchy) stress under the plane-stress condition $\sigma_{33}=0$ are \cite{anssaribenam2021modelling}
\begin{align}
    \sigma_{11} &= 2\. \gamma^2\,W_{,1}\,,
    \qquad
    \sigma_{22} = -2\. \gamma^2\, W_{,2}\,,
    \qquad
    \sigma_{12}=\sigma_{21}=2\.\gamma\.(W_{,1}+W_{,2})
    \label{Eq.1}
\end{align}
where $\gamma$ is the amount of shear.
For the $I_1$-only energies considered here, we have $W_{,2}=0$ and thus obtain
\begin{equation} \label{Eq.3}
	\ddd{\sigma_{12}}{\gamma}
    =2\.W_{,1} + 2\.\gamma\.\dd\gamma W_{,1}(3+\gamma^2)
    =2\.W_{,1}+4\.\gamma^2\,W_{,11}\,.
\end{equation}
Hence $W_{,1}>0$ and $W_{,11}\geq0$ are sufficient for $\sigma_{12}$ to be strictly increasing in $\gamma$.

The factorization \eqref{eq:I1EqualLoad} shows that this mechanism is exhaustive for $I_1$-only energies, i.e.
\begin{equation}
    \Phi(x,y)=0
    \qquad\iff\qquad
    f'(I_1(x,y))=0
\end{equation}
for $x\neq y$.
Hence, all asymmetric equal-load states in this class arise from such zero-load level sets.
It is also useful to clarify the relation with convexity.
For an $I_1$-only energy, the infinitesimal shear modulus is $\mu=2\.f'(3)$.
If $\mu>0$ and $f$ is convex on $[3,\infty)$, then $f'$ is non-decreasing and therefore
\begin{equation}
    f'(I_1)\geq f'(3)=\frac{\mu}{2}>0
    \qquad\forall\;I_1\geq3\,.
\end{equation}
Hence, under the physically natural assumption $\mu>0$, convexity of $f$ already excludes roots of $f'$ and therefore excludes such non-radial zero-load states.
Conversely, the existence of a root $f'(I_\ast)=0$ with $I_\ast>3$ necessarily implies a loss of convexity somewhere between $I_1=3$ and $I_1=I_\ast$.
Purely mathematically, convexity alone would not exclude such a root if positive reference stiffness were abandoned.\footnote{For example, $f(I_1)=(I_1-I_\ast)^2$ with $I_\ast>3$ is convex and satisfies $f'(I_\ast)=0$, but it has the negative infinitesimal shear modulus $\mu=4\.(3-I_\ast)<0$.}

%
%
%
%%%%%%%%%%%%%%%%%%%%%%%%%%%%%%%%%%%%%%%%%%%%%%%%%%%%%%%

\subsubsection{Motivation for an $I_2$-dependence}

Despite their simplicity and usefulness, $I_1$-only models share a number of well-known limitations in certain deformation modes.
The details of these limitations may be found in \cite{anssaribenam2021central}, and explicit boundary-value examples in \cite{wineman2005some} and \cite{horgan2012importance}.
However, an overview of these limitations, which is revisited in the following, may be classified into three main categories.

From the perspective of modelling accuracy, it has been demonstrated \textit{inter alia} in \cite{Pucci_Saccomandi_2002} on using the Mooney space and the Gent model \cite{gent1996new} that the predictions of $I_1$-only strain energies deviate considerably from the experimental data at small deformations.
The addition of an $I_2$ term overcomes this deficiency.
Similarly, some complex behaviours of more advanced soft materials, such as the soft elasticity plateau in liquid crystal elastomers, may not be accurately captured by an $I_1$-only model.
The addition of the simplest of $I_2$ terms, such as that of a Mooney term \cite{mooney1940theory}, improves the modelling capability in this regard substantially, e.g.\ see the examples given in \cite{anssaribenam_i2s_world}.

For example, Destrade, Pucci and Saccomandi \cite{destrade2019generalization} show that generalized Neo--Hookean solids, i.e.\ $I_1$-only materials, form a restrictive subclass in nonlinear shear-wave propagation: general incompressible isotropic solids exhibit coupling between in-plane and anti-plane motions, whereas purely linearly polarized nonlinear shear waves are possible only for special constitutive classes.
This provides an independent indication that an $I_1$-only constitutive response is too restrictive for some nonlinear wave phenomena.

Second, from the point of view of the universal relationships \cite{beatty1987class}, it is easy to show that even for some fundamental boundary value problems, $I_1$-only strain energies fail to capture or predict the whole behaviour.
For example, in the simple-shear deformation introduced above in \eqref{Eq.1}, an $I_1$-only strain energy necessarily predicts $\sigma_{22}=0$.
Experimental observations for soft tissue reported by Destrade et al.\ \cite{destrade2015extreme} exhibit a non-trivial normal response under simple shear, showing that this universal $I_1$-only prediction is not generally adequate.
Another example may be that of the simple torsion of a solid circular cylinder.
Horgan and Saccomandi \cite{horgan1999simple} have shown that for all $I_1$-only models the following universal relationship $N=-\frac{\vartheta}{2}\.M$ exists between the amount of twist per unit length $\vartheta$, the axial force $N$ and the moment $M$.
However, this prediction produces large departures from the experimental data, which is alleviated by adding the simple Mooney $I_2$ term \cite{horgan1999simple}.
These examples expose important limitations of $I_1$-only models and provide further constitutive motivation for including an $I_2$-dependence when such deformation modes are to be represented.
In an extreme case, $I_2$ terms may be considered as a dedicated class of $I_2$-only models, as recently studied by Kuhl and Goriely \cite{kuhl2024i}.
Under homogeneous simple shear with the plane-stress convention used above, every strictly increasing $I_2$-only model predicts $\sigma_{22}=-2\gamma^2f'(I_2)<0$ and therefore the positive Poynting effect; such models cannot reproduce the reverse Poynting effect in this setting.

The classical Mooney $I_2$ term
\begin{equation}
    W(I_2)=\frac{\mu}{2}\.(I_2-3)\,,\qquad\mu>0
\end{equation}
may act as an $I_2$-only model to capture the non-linearities of the deformation at lower stretches.
At the other end of the spectrum, the Demiray-type model \cite{Demiray_1972}
\begin{equation}
    W(I_2)=\frac{\mu}{2\.k}\left[e^{k(I_2-3)}-1\right],\qquad\mu,k>0
\end{equation}
or the Gent-type limiting chain extensibility model mapped onto $I_2$ space as
\begin{equation}
    W(I_2)=-\frac{\mu J_m}{2}\log\left(1-\frac{I_2-3}{J_m}\right),\qquad\mu,J_m>0
\end{equation}
may represent the increased stiffening with an increase in deformation using $I_2$.
These examples provide a strong constitutive motivation for including an $I_2$-dependence when a broader range of deformation modes is to be represented.

%
%
%
%%%%%%%%%%%%%%%%%%%%%%%%%%%%%%%%%%%%%%%%%%%%%%%%%%%%%%%

\subsection{TK-bifurcation for energies depending only on $I_2$}\label{sec:onlyI2}
This class, in which the first invariant $I_1$ is absent altogether, is the extreme-Mooney material of Hill \cite{kuhl2024i,hill1973partial}
\begin{equation}
    W(I_1,I_2)=f(I_2)\,,\qquad
    \gred (x,y)= f\biggl(\frac{1}{x^2}+\frac{1}{y^2}+x^2\.y^2\biggr)\,.
\end{equation}
Since $W_{,1}=0$ and $W_{,2}=f'(I_2)>0$, the local TK-degeneracy condition introduced in \eqref{eq:TKCondition} reduces to
\begin{equation}
    c(s)=\frac{W_{,1}(I_1(s),I_2(s))}{W_{,2}(I_1(s),I_2(s))}=0\,.
\end{equation}
Consequently, the local TK-degeneracy condition is
\begin{equation}
    0=q(s)
    \qquad\iff\qquad
    \frac{s^8-3s^2}{s^6+1}=0
    \qquad\iff\qquad
    s=\sqrt[6]{3}\,.
\end{equation}
Thus, every strictly increasing $I_2$-only energy possesses the same universal local TK-degeneracy point
\begin{equation}
    s_{\rm TK}=\sqrt[6]{3}\approx1.20094\,.
\end{equation}
In this particular class, the local degeneracy is accompanied by an actual asymmetric equal-load branch.
After removing the factor $x-y$, the remaining equal-load equation is
\begin{equation}
    \Psi(x,y)\colonequals x^2+x\.y+y^2-x^4\.y^4=0\,.
\end{equation}
Thus, not only the critical stretch but the complete reduced asymmetric equal-load curve is independent of the particular strictly increasing function $f$.
At the radial degeneracy point $s_{\rm TK}^6=3$,
\begin{equation}
    \Psi(s_{\rm TK},s_{\rm TK})=0\,,
    \qquad
    \D\Psi(s_{\rm TK},s_{\rm TK})=\left.\matr{2\.x+y-4\.x^3y^4\\x+2\.y-4\.x^4y^3}\right|_{x=y=s_{\rm TK}}
    =-9\.s_{\rm TK}\matr{1\\1}\neq0\,.
\end{equation}
Hence, by the implicit function theorem, a local solution curve of $\Psi(x,y)=0$ passes through $(s_{\rm TK},s_{\rm TK})$.
Since the diagonal does not satisfy $\Psi(s,s)=0$ in a neighbourhood of $s_{\rm TK}$ except at $s=s_{\rm TK}$ itself, this curve contains asymmetric states and therefore constitutes an actual TK-branch, cf.\ Figure~\ref{fig:2} (left).
Moreover, the common radial dead load at the critical point is positive, since
\begin{equation}
    \alpha(s_{\rm TK})
    =
    2\.f'(I_2(s_{\rm TK}))\left(s_{\rm TK}^3-\frac{1}{s_{\rm TK}^3}\right)>0\,.
\end{equation}
Hence, the branch emerging at $s_{\rm TK}$ corresponds locally to the classical positive-dead-load Treloar--Kearsley problem.

%
%
%
%%%%%%%%%%%%%%%%%%%%%%%%%%%%%%%%%%%%%%%%%%%%%%%%%%%%%%%
\section{Local TK-criteria for energies with general $I_1$- and $I_2$-dependence}
\label{sec:general_I1_and_I2}
Throughout this section, we assume $W_{,2}>0$ along the radial tensile branch so that the quotient $c(s)$ is well defined.
We consider the general case
\begin{equation}
    \gred (x,y)= W(I_1,I_2) 
    =W\left(x^2+y^2+\frac{1}{x^2y^2},\frac{1}{x^2}+\frac{1}{y^2}+x^2\.y^2\right).
\end{equation}
We already derived the sufficient local TK-non-degeneracy condition \eqref{eq:TKNoBifurcation} for this case, i.e.
\begin{equation}
    c(s)>q(s)=s^2-\frac{4\.s^2}{s^6+1}\qquad\forall\;s>1
    \qquad\text{with}\qquad
    c(s)=\frac{W_{,1}\left(2\.s^2+\frac{1}{s^4},\frac{2}{s^2}+s^4\right)}{W_{,2}\left(2\.s^2+\frac{1}{s^4},\frac{2}{s^2}+s^4\right)}\,.
    \label{eq:TKBifurcationConditionI1I2}
\end{equation}

%
%
%
%%%%%%%%%%%%%%%%%%%%%%%%%%%%%%%%%%%%%%%%%%%%%%%%
\subsection{Sufficient condition for local TK-non-degeneracy}

\begin{figure}[h!]
    \centering
    \includegraphics[width=0.7\linewidth]{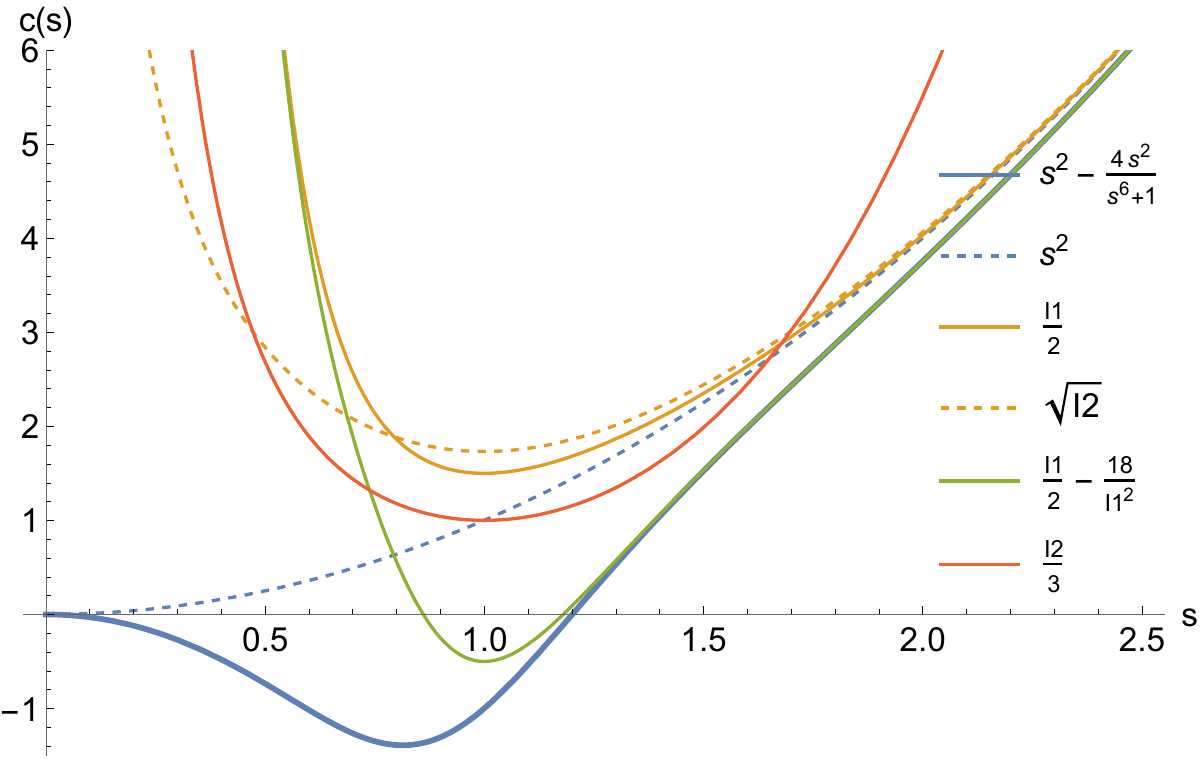}
    \caption{Sufficient local TK-non-degeneracy condition $q(s)=s^2-\frac{4\.s^2}{s^6+1}$ (blue line) in comparison with several expressions $c(s)$. The green curve corresponds to the $c_1=18$ candidate from Section~\ref{sec:marginalTKCandidate}, while the red curve corresponds to the non-convex example \eqref{eq:nonConvexExample}. The marginal energy constructed in Appendix~\ref{app:marginalTK} would coincide exactly with $q(s)$ for $s>1$.}
    \label{fig:TKConditionPlot}
\end{figure}

If we want to exclude a local TK-degeneracy for a given energy $W(I_1,I_2)$, it is sufficient to verify \eqref{eq:TKBifurcationConditionI1I2}.
We can check the inequality numerically by checking that the curve $c(s)$ is always above $q(s)$ (blue line in Figure~\ref{fig:TKConditionPlot}).
 
\begin{figure}[h!]
    \centering
    \includegraphics[width=0.7\linewidth]{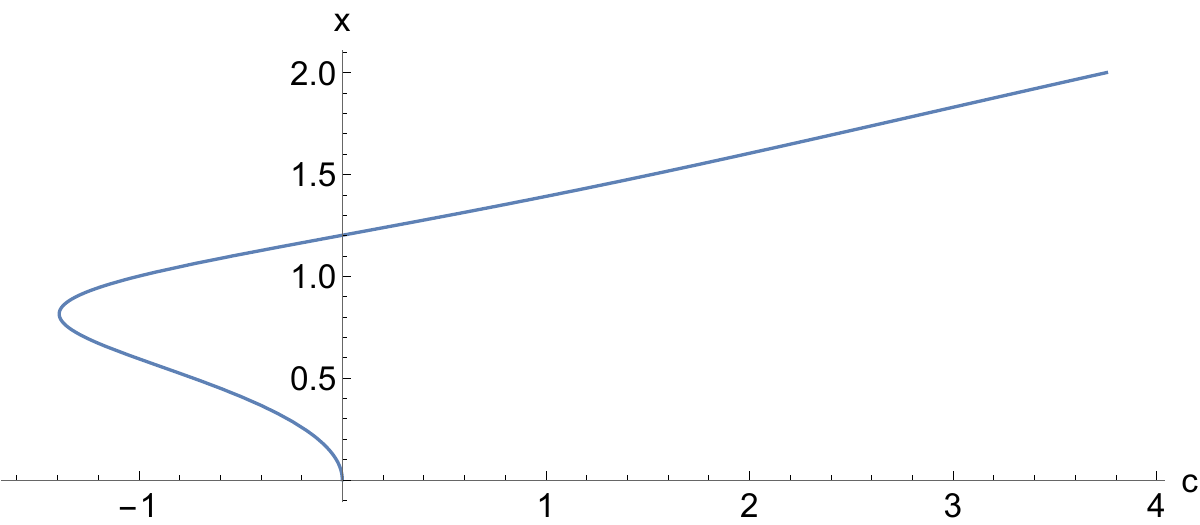}
    \caption{Numerical solution of $c=\frac{x^8-3\.x^2}{x^6+1}$ where the local TK-degeneracy condition is satisfied, e.g.\ for $c=1$ we have $x\approx1.39179$.}
    \label{fig:TKConditionConstant}
\end{figure}

In the following, we derive constitutive conditions on $W(I_1,I_2)$ which guarantee this inequality directly.
As a direct result, we note that $c(s)\geq s^2$ (blue dashed line in Figure~\ref{fig:TKConditionPlot}) always ensures \eqref{eq:TKBifurcationConditionI1I2}.
Certain simple expressions allow for this, e.g.
\begin{align}
    c(s)&=\frac{W_{,1}(I_1(s),I_2(s))}{W_{,2}(I_1(s),I_2(s))}\geq\frac12\.I_1(s)=s^2+\frac{1}{2\.s^4}>s^2\\
    \text{and}\qquad
    c(s)&=\frac{W_{,1}(I_1(s),I_2(s))}{W_{,2}(I_1(s),I_2(s))}\geq\sqrt{I_2(s)}=\sqrt{s^4+\frac{2}{s^2}}>s^2\,,
\end{align}
also combinations such as
\begin{equation}
    \frac{W_{,1}(I_1(s),I_2(s))}{W_{,2}(I_1(s),I_2(s))}
    \geq
    \frac{\theta}{2}\.I_1(s)+(1-\theta)\.\sqrt{I_2(s)}>s^2,
    \qquad\theta\in[0,1]\,.
\end{equation}
Thus, a sufficient, but by no means necessary, constitutive condition for excluding a radial TK-bifurcation is
\begin{equation}
    W_{,1}(I_1,I_2)
    \geq
    \left(\frac{\theta}{2}\.I_1+(1-\theta)\.\sqrt{I_2}\right)W_{,2}(I_1,I_2),
    \qquad\theta\in[0,1]\,.
    \label{eq:TKconstitutiveCondition}
\end{equation}
The two-term Mooney--Rivlin model
\begin{equation}
    W(I_1,I_2)=C_1\.I_1+C_2\.I_2\,,
    \qquad C_1,C_2>0,
\end{equation}
does not satisfy the sufficient condition \eqref{eq:TKconstitutiveCondition} globally.
Its local TK-behaviour can nevertheless be determined directly, since $c(s)=\frac{C_1}{C_2}=\mathrm{const}$.
The local TK-degeneracy condition is therefore
\begin{equation}
    c(s)=\frac{W_{,1}(I_1(s),I_2(s))}{W_{,2}(I_1(s),I_2(s))}
    =\frac{C_1}{C_2}=q(s)\,.
\end{equation}
Moreover,
\begin{equation}
    q'(s)
    =\frac{2s\left(s^{12}+10s^6-3\right)}{(s^6+1)^2}>0
    \qquad\forall\;s>1\,,
\end{equation}
so every positive ratio $\frac{C_1}{C_2}>0$ corresponds to a unique radial TK-degeneracy stretch, cf.\ Figure~\ref{fig:TKConditionConstant}.

\begin{figure}[h!]
    \centering
    \includegraphics[width=0.4\linewidth]{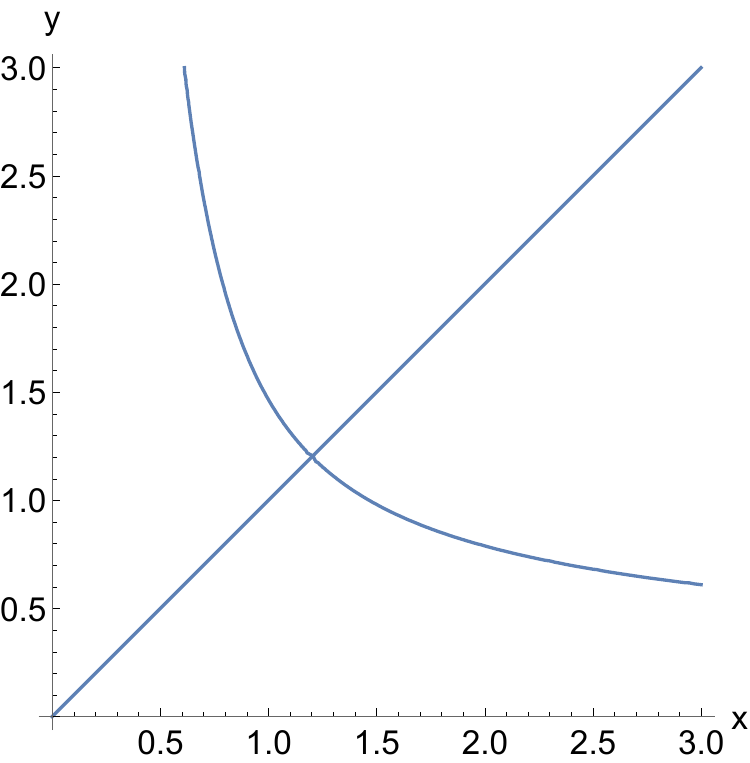}
    \hfill
    \includegraphics[width=0.4\linewidth]{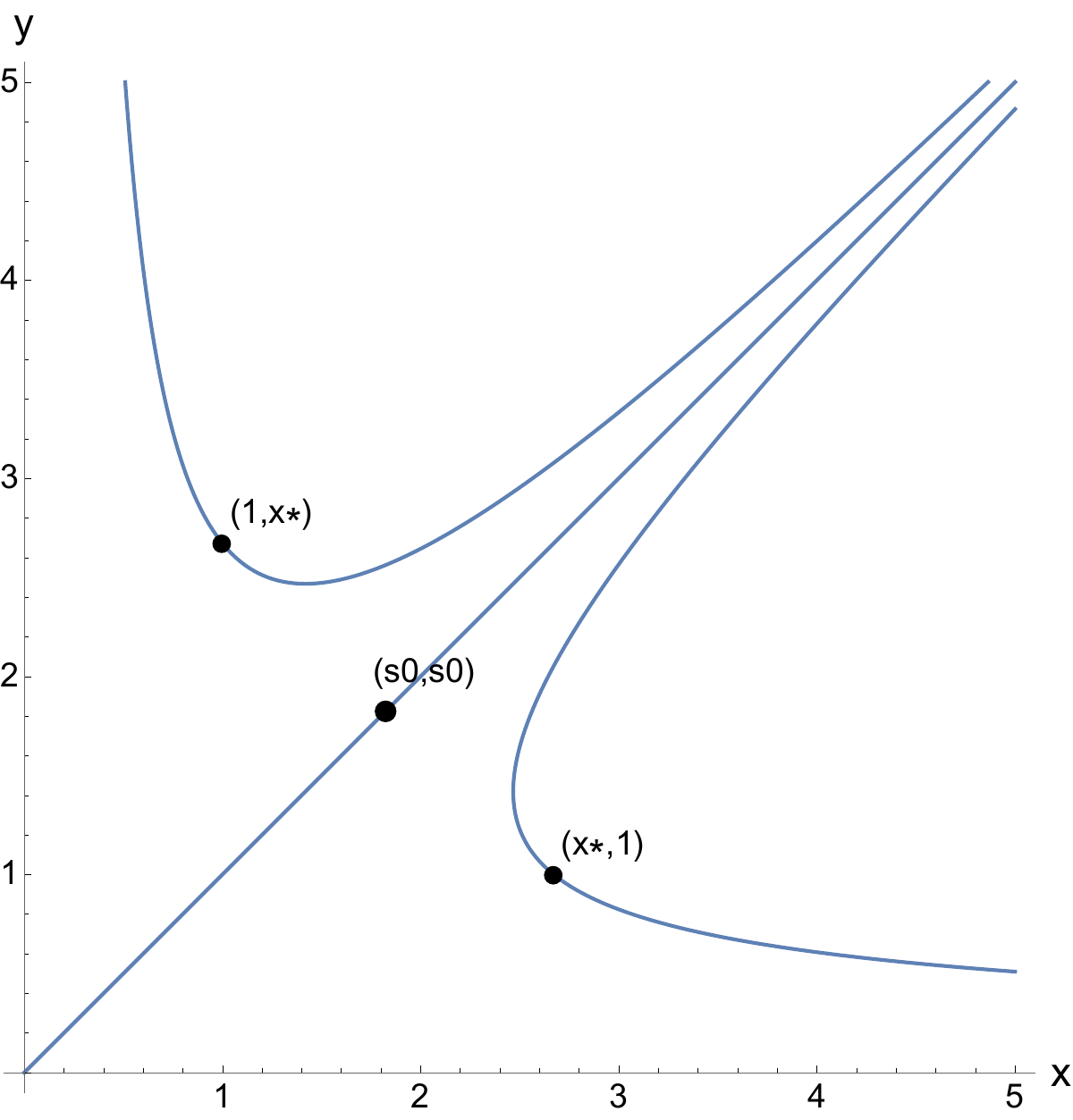}
    \caption{Left: Implicit solution curve of the reduced equal-load equation $\Psi(x,y)=x^2+x\.y+y^2-x^4\.y^4=0$ for $I_2$-only models, where the asymmetric equal-load branch intersects the radial branch at the universal TK-degeneracy point $x=y=\sqrt[6]{3}\approx1.20094$.
    Right: Locally stable asymmetric equal-load states for $W(I_1,I_2)=\frac{\mu}{54}(I_1^2I_2-27)$ disconnected from the radial branch.
    The marked states $(x_\ast,1)$, $(1,x_\ast)$ and $(s_0,s_0)$ correspond to the same dead load $\alpha\approx19.9432\.\mu$.}
    \label{fig:2}
\end{figure}

Interestingly, the local condition $c(s)>q(s)$ along the radial branch does not exclude disconnected asymmetric equal-load states.
As a simple example, consider
\begin{equation}
    W(I_1,I_2)
    =\frac{\mu}{54}(I_1^2\.I_2-27)\,,
    \qquad\mu>0\,.
\end{equation}
Then
\begin{equation}
    c(s)
    =\frac{W_{,1}(I_1(s),I_2(s))}{W_{,2}(I_1(s),I_2(s))}
    =\frac{2\.I_1(s)\.I_2(s)}{I_1(s)^2}
    =2\.\frac{I_2(s)}{I_1(s)}
\end{equation}
and a direct calculation gives
\begin{equation}
    c(s)-q(s)
    =\frac{s^2\.(11s^6+7)}{(2s^6+1)(s^6+1)}>0
    \qquad\forall\;s>1\,.
\end{equation}
Hence, the complete radial tensile branch has positive local TK-stiffness.
Nevertheless, asymmetric equal-load states exist away from the radial branch.
Along $y=1$, we have
\begin{equation}
    I_1(x,1)=x^2+1+\frac{1}{x^2}=I_2(x,1)\,,
    \qquad W_{,1}=\frac{\mu}{27}I_1^2,
    \qquad W_{,2}=\frac{\mu}{54}I_1^2.
\end{equation}
Substitution into the asymmetric equal-load equation \eqref{eq:TKasymmetric} gives
\begin{equation}
    0=W_{,1}(x^3+1)+W_{,2}(x^2+x+1-x^4)
    =\frac{\mu}{54}\.I_1^2\left[2(x^3+1)+x^2+x+1-x^4\right].
\end{equation}
Since $\mu>0$ and $I_1>0$, this is equivalent to
\begin{equation}
    0=x^4-2\.x^3-x^2-x-3
    =(x+1)(x^3-3\.x^2+2x-3)\,.
\end{equation}
The cubic factor possesses the positive root $x_\ast\approx2.67170$.
Thus, $(x_\ast,1)$ and, by symmetry, $(1,x_\ast)$ are asymmetric equal-load states.
Since $c(s)>q(s)$ for every $s>1$, the corresponding asymmetric solution component cannot intersect the radial tensile branch.
This example therefore shows explicitly that the absence of a radial Treloar--Kearsley bifurcation does not imply global uniqueness of homogeneous equal-load equilibria, cf.\ Figure~\ref{fig:2} (right).

In fact, both radial Hessian eigenvalues are strictly positive,
\begin{equation}
    \omega_{\rm TK}(s)
    =\mu\.\frac{(2\.s^6+1)(11\.s^6+7)}{27\.s^{12}}>0\,,
    \qquad \omega_{\rm rad}(s)
    =\mu\.\frac{56\.s^{18}+6\.s^{12}+45\.s^6+55}{27\.s^{12}}>0\,,
\end{equation}
for every $s>0$ and thus $\D^2\gred(s,s)\in\Sym^{++}(2)$.
Moreover, the disconnected asymmetric state is locally stable with respect to homogeneous dead-load perturbations, with Hessian eigenvalues $0.13895\.\mu$ and $79.95688\.\mu$ and positive common dead load
$\gred_{,x}(x_\ast,1)=\gred_{,y}(x_\ast,1)\approx19.9432\.\mu$.
Thus, even positive definiteness of the Hessian along the complete radial branch does not exclude disconnected, locally stable asymmetric equal-load states.
Access to such a branch requires a finite symmetry-breaking perturbation rather than a local bifurcation from the radial branch, and there is no reason to exclude such an external event from occurring.

%
%
%
%
%%%%%%%%%%%%%%%%%%%%%%%%%%%%%%%%%%%%%%%%%%%%%%%%%%
\subsection{Additive split example}
We next consider the additive family
\begin{equation}
    W(I_1,I_2)=a\.I_1^{2\.m}+I_2^m,\qquad
    \gred (x,y)= a\left(x^2+y^2+\frac{1}{x^2y^2}\right)^{2\.m}+\left(\frac{1}{x^2}+\frac{1}{y^2}+x^2\.y^2\right)^m,\qquad \label{eq:additiveSplit}
\end{equation}
for some $m\in\N$ and $a\geq\frac14$. We compute
\begin{equation}
    W_{,1}(I_1,I_2)=2\.m\.a\.I_1^{2m-1},
    \qquad W_{,2}(I_1,I_2)=m\.I_2^{m-1},
    \qquad c(s)=\frac{W_{,1}(I_1,I_2)}{W_{,2}(I_1,I_2)}
    =2\.a\. I_1(s)\left(\frac{I_1(s)^2}{I_2(s)}\right)^{m-1}.
\end{equation}
For the principal stretches $\lambda_1,\lambda_2,\lambda_3>0$, we have
\begin{align}
    I_1^2-3\.I_2
    &=
    \left(\lambda_1^2+\lambda_2^2+\lambda_3^2\right)^2-3\left(\lambda_1^2\lambda_2^2+\lambda_1^2\lambda_3^2+\lambda_2^2\lambda_3^2\right)
    =
    \frac12\left[(\lambda_1^2-\lambda_2^2)^2+(\lambda_1^2-\lambda_3^2)^2+(\lambda_2^2-\lambda_3^2)^2\right]
    \geq0
\end{align}
which immediately implies $\frac{I_1^2}{I_2}\geq3$. Therefore, we obtain for $m\geq1$ and $a\geq\frac14$ that
\begin{equation}
    c(s)\geq2\.a\.I_1(s)\.3^{m-1}\geq2\.a\.I_1(s)\geq\frac12\.I_1(s)=s^2+\frac{1}{2s^4}>s^2>q(s)\qquad\forall\;s>1\,.
\end{equation}
Consequently, $\omega_{\rm TK}(s)>0$ along the entire equibiaxial tensile branch, and a radial Treloar--Kearsley bifurcation is excluded.

%
%
%
%
%%%%%%%%%%%%%%%%%%%%%%%%%%%%%%%%%%%%%%%%%%%%%%%%%%
\subsection{Approaching the marginal TK-degeneracy condition}
\label{sec:marginalTKCandidate}
We start from the simple energy
\begin{equation}
    W(I_1,I_2)=\frac14\.I_1^2+I_2\,,
    \qquad
    \gred (x,y)= \frac14\left(x^2+y^2+\frac{1}{x^2y^2}\right)^2+\frac{1}{x^2}+\frac{1}{y^2}+x^2\.y^2,
\end{equation}
which belongs to the family \eqref{eq:additiveSplit} with $m=1$ and $a=\frac14$ and therefore satisfies the local TK-non-degeneracy condition, cf.\ yellow line in Figure~\ref{fig:TKConditionPlot}.
We now add a correction which progressively reduces the quotient $c(s)$ towards the marginal curve $q(s)$.
Note that this is a purely mathematical counterexample and is not intended as an empirically admissible constitutive model.
For this, we consider the more suitable candidate
\begin{equation}
    W(I_1,I_2)=\frac14 I_1^2+\frac{c_1}{I_1}+I_2\,,\qquad c_1>0\,.
\end{equation}
This candidate violates the first empirical inequality in $I_1$ if
\begin{equation}
    W_{,1}=\frac{1}{2}\.I_1-\frac{c_1}{I_1^2}=0
    \qquad\iff\qquad
    \sqrt[3]{2\.c_1}=I_1>3
    \qquad\iff\qquad
    c_1>\frac{27}{2}
\end{equation}
We compute
\begin{equation}
    \D W(I_1,I_2)=\matr{\frac{1}{2}\.I_1-\frac{c_1}{I_1^2}\\1},
\end{equation}
and thus
\begin{align}
    c(s)&=\frac{W_{,1}\left(2\.s^2+\frac{1}{s^4},\frac{2}{s^2}+s^4\right)}{W_{,2}\left(2\.s^2+\frac{1}{s^4},\frac{2}{s^2}+s^4\right)}
    =\frac{1}{2}\.\left(2\.s^2+\frac{1}{s^4}\right)-\frac{c_1}{\left(2\.s^2+\frac{1}{s^4}\right)^2}\notag\\
    &=s^2+\frac{1}{2\.s^4}-\frac{c_1\.s^8}{(2\.s^6+1)^2}
    =s^2+\frac{4\.s^{12}+4s^6+1-2\.c_1\.s^{12}}{2\.s^4\.(2\.s^6+1)^2}
    =s^2-\frac{(2\.c_1-4)\.s^{12}-4s^6-1}{2\.s^4\.(2\.s^6+1)^2}\,.
\end{align}
Therefore, it remains to show that
\begin{align}
    &&\frac{(2\.c_1-4)\.s^{12}-4s^6-1}{2\.s^4\.(2\.s^6+1)^2}&<\frac{4\.s^2}{s^6+1}&&\forall\;s>1\notag\\
    &\iff&\left((2\.c_1-4)\.s^{12}-4s^6-1\right)(s^6+1)&<8\.s^6\.(2\.s^6+1)^2&&\forall\;s>1\notag\\
    &\iff& (2\.c_1-4)\.s^{18}+(2\.c_1-8)\.s^{12}-5\.s^6-1&<32\.s^{18}+32\.s^{12}+8\.s^6&&\forall\;s>1\notag\\
    &\iff& (36-2\.c_1)\.s^{18}+(40-2\.c_1)\.s^{12}+13\.s^6+1&>0&&\forall\;s>1\,.
\end{align}
Thus, $c_1\leq18$ guarantees local TK-non-degeneracy, cf.\ green line in Figure~\ref{fig:TKConditionPlot}.
At the limiting value $c_1=18$, the first empirical inequality is already violated at the reference configuration,
\begin{equation}
    W_{,1}(3,3)=\frac32-\frac{18}{9}=-\frac12<0\,,
    \qquad\text{while}\qquad
    \mu=2\left[W_{,1}(3,3)+W_{,2}(3,3)\right]=1>0\,.
\end{equation}
Hence, this example retains a positive infinitesimal shear modulus but lies outside the weak empirical inequalities used elsewhere in the paper.
The limiting objective is to enforce equality $c(s)=q(s)$ along the entire radial tensile branch.
The resulting marginal TK-degeneracy energy has zero incremental stiffness in the symmetry-breaking direction at every radial state and is constructed explicitly in Appendix~\ref{app:marginalTK}.

%
%
%
%
%%%%%%%%%%%%%%%%%%%%%%%%%%%%%%%%%%%%%%%%%%%%%%%%%%
\subsection{A non-convex reduced energy $\gred$ without local TK-degeneracy}
\label{sec:nonConvexCandidate}
\begin{figure}[h!]
    \centering
    \includegraphics[width=0.5\textwidth]{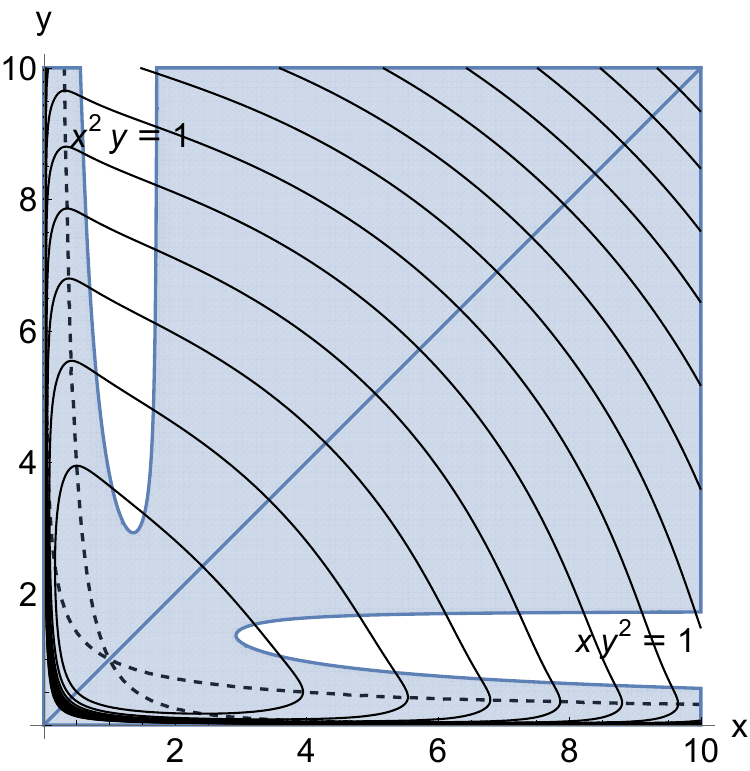}
    \caption{Region of convexity of $\gred$ in blue, together with its iso-energy contours in black.
    The white regions indicate loss of convexity of $\gred$.
    The dashed curves identify the deformation paths along which $\gred_{,x}=0$ or $\gred_{,y}=0$, respectively.}
    \label{fig:exampleEnergy}
\end{figure}

We will now consider the example\footnote{For $W(I_1,I_2)=I_1+\gamma\log I_2$, a local radial TK-degeneracy becomes possible for $\gamma\gtrsim3.69$.}
\begin{equation}
    W(I_1,I_2)=I_1+3\.\log I_2\,,\qquad
    \gred (x,y)= x^2+y^2+\frac{1}{x^2y^2}+3\.\log\left(\frac{1}{x^2}+\frac{1}{y^2}+x^2\.y^2\right)\,.
    \label{eq:nonConvexExample}
\end{equation}
We check for the TK-bifurcation condition \eqref{eq:TKBifurcationConditionI1I2} with 
\begin{align}
    c(s)=\frac{W_{,1}\left(2\.s^2+\frac{1}{s^4},\frac{2}{s^2}+s^4\right)}{W_{,2}\left(2\.s^2+\frac{1}{s^4},\frac{2}{s^2}+s^4\right)}
    =\frac{I_2}{3}
    =\frac{1}{3}\left(\frac{2}{s^2}+s^4\right).
\end{align}
We further observe that
\begin{align}
    c(s)-q(s)&=\frac{1}{3}\left(\frac{2}{s^2}+s^4\right)
    -\left(s^2-\frac{4s^2}{s^6+1}\right)\notag\\
    &=\frac{s^{12}-3s^{10}+3s^6+9s^4+2}{3s^2(s^6+1)}
    = \frac{s^4\left(s^8-3s^6+9\right)+3s^6+2}{3s^2(s^6+1)}\,.
\end{align}
The denominator is strictly positive for all $s>0$. For the only potentially negative contribution in the numerator, we set $t=s^2>0$ and consider
\begin{equation}
    h(t)\colonequals t^4-3t^3+9\,,
    \qquad h'(t)=t^2(4t-9)\,.
\end{equation}
Thus, $h$ attains its minimum on $\Rp$ at $t=9/4$, with $h\bigl(\frac{9}{4}\bigr)=\frac{3^8}{2^8}-\frac{3^7}{2^6}+9=\frac{117}{256}>0$.
Consequently, $\omega_{\rm TK}(s)>0$ for all $s>1$ and hence the radial branch is locally TK-nondegenerate for all $s>1$ (red line in Figure~\ref{fig:TKConditionPlot}), although $\gred$ is \textbf{not globally convex}, see Figure~\ref{fig:exampleEnergy}.

%
%
%
%
%%%%%%%%%%%%%%%%%%%%%%%%%%%%%%%%%%%%%%%%%%%%%%%%%%
\subsection{Non-convex transformations preserving the equal-load problem}

In addition to the non-convex example \eqref{eq:nonConvexExample}, we may apply a strictly increasing scalar transformation to a convex reduced energy in order to destroy convexity while preserving its complete equal-load set.
Let $\gredhat=\phi\circ\gred$ with $\phi'>0$.
Then
\begin{equation}
    \widehat\Phi(x,y)
    =\phi'(\gred(x,y))\.\Phi(x,y)\,,
\end{equation}
and therefore $\widehat\Phi(x,y)=0$ if and only if $\Phi(x,y)=0$.
Thus, every differentiable scalar transformation $\phi$ with $\phi'>0$ preserves the complete equal-load set.
Whenever $W_{,2}\neq0$, it also leaves the quotient $c(s)$ unchanged.
This preservation concerns the equal-load equation only while the actual stress level is not preserved, since $\D\gredhat=\phi'(\gred)\.\D\gred$, so the corresponding dead load is rescaled by the factor $\phi'(\gred)$.
For the particular transformation used below, $\phi$ is also bounded from above, so the transformed energy is not coercive.
We now choose the particular strictly increasing but concave transformation for $k>0$
\begin{equation}
    \phi(z)=\frac{1-e^{-kz}}{k}\,,
    \qquad\text{with}\qquad
    \phi'(z)=e^{-kz}>0\,,
    \quad 
    \phi''(z)=-k\.e^{-kz}<0\,.
\end{equation}
Since $\phi'>0$, the complete equal-load set is unchanged by the preceding argument.
The effect on convexity is obtained from
\begin{equation}
    \D^2\gredhat
    =e^{-k\gred}\left[\D^2\gred-k\.\D\gred\otimes\D\gred\right].
    \label{eq:transformedHessian}
\end{equation}
Thus, the transformation introduces a negative semidefinite rank-one contribution without changing the equal-load solutions.

At a radial state $(s,s)$, where $\D\gred(s,s)=\alpha(s)(1,1)^T$, the negative rank-one term $\D\gred\otimes\D\gred$ acts exclusively in the radial direction and is orthogonal to $(1,-1)$.
Thus,
\begin{equation}
    \widehat\omega_{\rm TK}(s)
    =e^{-k\gred(s,s)}\.\omega_{\rm TK}(s)\,,
    \qquad
    \widehat\omega_{\rm rad}(s)
    =e^{-k\gred(s,s)}
    \left(\omega_{\rm rad}(s)-2k\.\alpha(s)^2\right).
\end{equation}
At an arbitrary prescribed radial state $s_0>1$ with $\alpha(s_0)\neq 0$, we can choose $k>\cfrac{\omega_{\rm rad}(s_0)}{2\.\alpha(s_0)^2}$ which implies $\widehat\omega_{\rm rad}(s_0)<0$.
Conversely, if $\gred$ is strictly convex, the reference configuration is stress-free, and the radial branch exists for all $s\geq1$, then every $k>0$ destroys the convexity of the one-dimensional radial energy $s\mapsto\gredhat(s,s)$ somewhere along that branch.
Indeed, define $h(s)\colonequals\gred(s,s)$.
Then $h'(s)=2\.\alpha(s)$ and $h''(s)=2\.\omega_{\rm rad}(s)$, while strict convexity and $\alpha(1)=0$ imply $h'(s)>0$ for $s>1$.
The transformed energy along the radial branch is given by
\begin{equation}
    \widehat h(s)=\phi(h(s))
    =\frac{1-e^{-k h(s)}}{k}\,,
    \qquad
    \widehat h''(s)
    =e^{-kh(s)}\left[h''(s)-k\.h'(s)^2\right].
\end{equation}
Since the exponential factor is strictly positive, radial convexity of $\widehat h$ would require
\begin{equation}
    h''(s)-k\.h'(s)^2\geq0
    \qquad\implies\qquad
    \dds\left[\frac{1}{h'(s)}\right]=-\frac{h''(s)}{h'(s)^2}\leq-k\,.
\end{equation}
Therefore, integration from any $s_0>1$ would eventually force $\frac{1}{h'(s)}<0$, contradicting $h'(s)>0$.

%
%
%
%%%%%%%%%%%%%%%%%%%%%%%%%%%%%%%%%%%%%%%%%%%%%%%%%%%%%%%
\subsection{Exponential energy ansatz}
In this section, we consider a two-invariant exponential ansatz motivated by Demiray--Fung-type exponential energies \cite{Demiray_1972,Fung_model_79},
\begin{equation}
    W(I_1,I_2)=e^{\alpha\.(I_1-3)}+e^{\beta\.(I_2-3)}-2\,,
    \qquad\alpha,\beta>0\,.
\end{equation}
We compute $W_{,1}(I_1,I_2)=\alpha\.e^{\alpha\.(I_1-3)}$ and $W_{,2}(I_1,I_2)=\beta\.e^{\beta\.(I_2-3)}$.
The radial quotient for this family is given by
\begin{equation}
    c(s)=\frac{W_{,1}\left(2\.s^2+\frac{1}{s^4},\frac{2}{s^2}+s^4\right)}{W_{,2}\left(2\.s^2+\frac{1}{s^4},\frac{2}{s^2}+s^4\right)}
    =\frac{\alpha\.e^{\alpha\.(2\.s^2+\frac{1}{s^4}-3)}}{\beta\.e^{\beta\.(\frac{2}{s^2}+s^4-3)}}
    =\frac\alpha\beta\.e^{2\.\alpha\.s^2+\frac{\alpha}{s^4}-\frac{2\beta}{s^2}-\beta\.s^4+3(\beta-\alpha)}.
\end{equation}
With $-\beta\.s^4$ as the leading exponent, we have $c(s)\to0$ for $s\to\infty$ while $q(s)\to\infty$.
At the reference configuration, $c(1)=\frac{\alpha}{\beta}>0>-1=q(1)$.
Hence, by continuity, there exists at least one $s_\ast>1$ such that
$c(s_\ast)=q(s_\ast)$, or equivalently $\omega_{\rm TK}(s_\ast)=0$.
Thus, this family necessarily develops a local radial TK-degeneracy.
Whether the degeneracy gives rise to an actual asymmetric branch is a separate nonlinear question.

A second exponential family is
\begin{equation}
    W(I_1,I_2)=e^{\alpha\.(I_1^2-9)}+e^{\beta\.(I_2-3)}-2\,,\qquad\alpha,\beta>0\,.
\end{equation}
We compute $W_{,1}(I_1,I_2)=2\alpha\.I_1\.e^{\alpha\.(I_1^2-9)}$ and $W_{,2}(I_1,I_2)=\beta\.e^{\beta\.(I_2-3)}$.
The radial quotient for this family is given by
\begin{equation}
    c(s)=\frac{W_{,1}\left(2\.s^2+\frac{1}{s^4},\frac{2}{s^2}+s^4\right)}{W_{,2}\left(2\.s^2+\frac{1}{s^4},\frac{2}{s^2}+s^4\right)}
    =2\frac\alpha\beta\left(2\.s^2+\frac{1}{s^4}\right)\.e^{\alpha\left(4\.s^4+\frac{4}{s^2}+\frac{1}{s^8}-9\right)-\beta\left(\frac{2}{s^2}+s^4-3\right)}.
\end{equation}
Now, we need to impose $\alpha\geq\frac{\beta}{4}$.
Since $I_1(s)>3$ for $s>1$, we have $I_1(s)^2-9>0$, and therefore
\begin{align}
    c(s)\geq
    \frac{1}{2}\left(2\.s^2+\frac{1}{s^4}\right)e^{\frac\beta4\.\frac{(s^2-1)^2(3s^4+2s^2+1)}{s^8}}
\end{align}
with the exponent being positive for all $s>1$.
Consequently,
\begin{equation}
    c(s)
    >\frac{1}{2}\left(2\.s^2+\frac{1}{s^4}\right)
    >s^2
    >s^2-\frac{4\.s^2}{s^6+1}\,,
\end{equation}
and hence the local radial TK-degeneracy is excluded for every $s>1$.
Thus, $\alpha\geq\frac\beta4$ is sufficient to exclude local radial TK-degeneracy.
In particular, no asymmetric TK-branch can bifurcate from the radial tensile branch.

Finally, we consider the general family
\begin{equation}
    W(I_1,I_2)=e^{f(I_1)}+e^{h(I_2)},
    \qquad
    f,h\in C^1([3,\infty))
\end{equation}
and compute $W_{,1}(I_1,I_2)=f'(I_1)\.e^{f(I_1)}$ and $W_{,2}(I_1,I_2)=h'(I_2)\.e^{h(I_2)}$.
The radial quotient for this family is given by
\begin{equation}
    c(s)
    =
    \left.\frac{f'(I_1)}{h'(I_2)}\.e^{f(I_1)-h(I_2)}\right|_{x=y=s}.
\end{equation}
Again, because
\begin{equation}
    \left.\frac{I_1}2\right|_{x=y=s}
    =\frac12\left(2\.s^2+\frac{1}{s^4}\right)=s^2+\frac{1}{2\.s^4}
    >s^2
    >s^2-\frac{4\.s^2}{s^6+1}\,,
\end{equation}
we can write the sufficient local TK-non-degeneracy condition
\begin{equation}
    \frac{f'(I_1)}{h'(I_2)}\.e^{\left(f(I_1)-h(I_2)\right)}\geq\frac{I_1}{2}\,.
\end{equation}
Assuming $h'(I_2)>0$ along the radial branch, a sufficient condition for excluding the local radial TK-degeneracy is
\begin{equation}
    2\,f'(I_1) \. e^{f(I_1)}\geq I_1\.h'(I_2) \, e^{h(I_2)}.
\end{equation}
This condition only needs to be tested for radial deformation states $x=y=s>1$.

%
%
%%%%%%%%%%%%%%%%%%%%%%%%%%%%%%%%%%%%%%%%%%%%%%%%%%%%%%%%

\subsection{The Carroll model}
\begin{figure}[h!]
    \centering
    \includegraphics[width=0.9\linewidth]{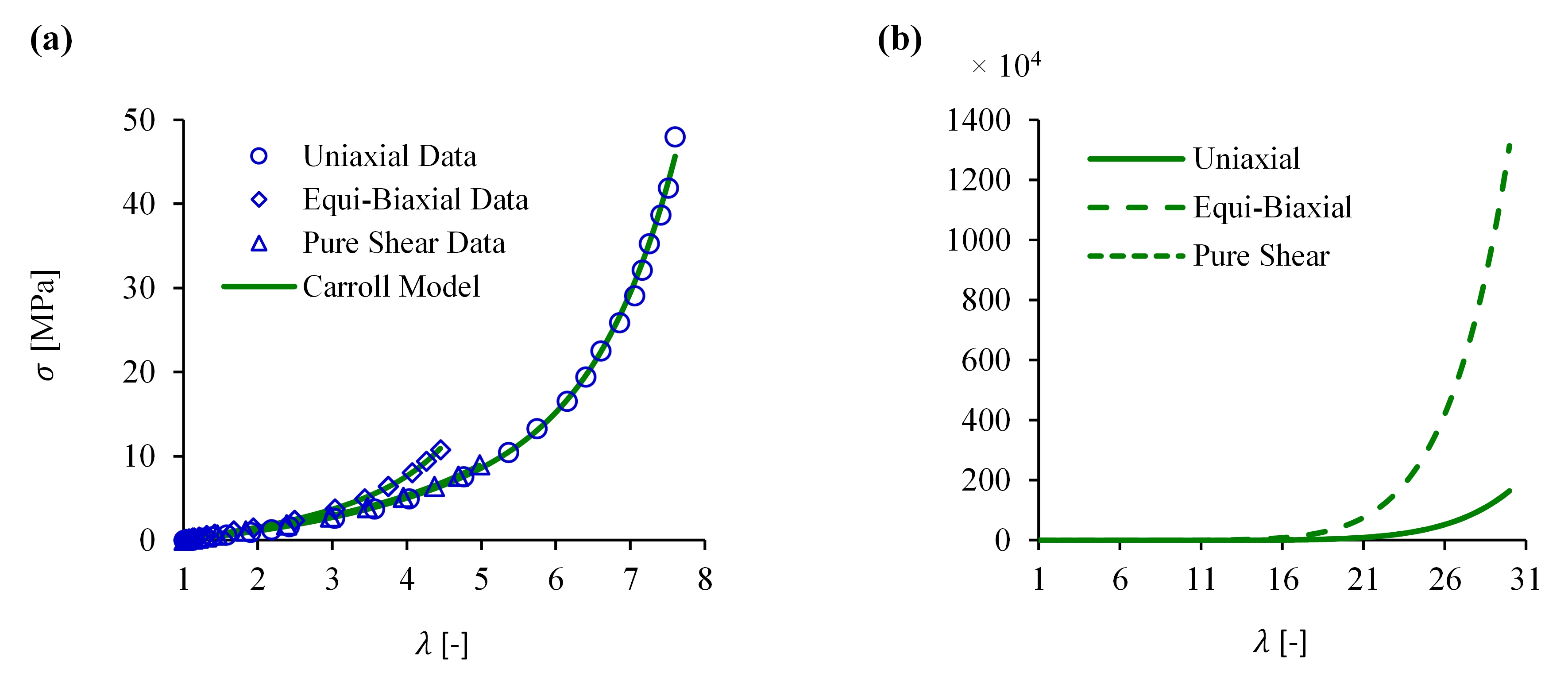} 
    \caption{(a) Comparison of the Carroll model with the Treloar dataset \cite{treloar1944stress} using the parameter set \eqref{eq:CarrollParameters}; (b) Model predictions beyond the experimental range, demonstrating the monotonic increase of the Cauchy stress $\sigma$ in stretch $\lambda$.}
    \label{Afshin_Carroll_Model_Treloar_Fitting}
\end{figure}

As an additional representative three-parameter model from the literature involving both invariants, we consider the three-parameter strain energy proposed by Carroll \cite{carroll2011strain},
\begin{equation}
    W(I_1,I_2)
    =A\.I_1+ B\.I_1^4+C\.\sqrt{I_2}\,,
    \qquad
    A,B,C>0\,.
    \label{eq:CarrollEnergy}
\end{equation}
Carroll \cite{carroll2011strain} constructed the model with reference to Treloar's experimental data, and the corresponding parameter set is also reported in \cite{steinmann2012hyperelastic}.
The corresponding derivatives of Carroll's strain energy with respect to the invariants are
\begin{equation}
    W_{,1}(I_1,I_2)
    =A+4\.B\.I_1^3\,,
    \qquad
    W_{,2}(I_1,I_2)
    =\frac{C}{2\sqrt{I_2}}\,.
\end{equation}
Consequently, along the radial branch $x=y=s$,
\begin{align}
    c(s)
    =\frac{W_{,1}(I_1(s),I_2(s))}{W_{,2}(I_1(s),I_2(s))}
    =
    \frac{2}{C}\.\sqrt{s^4+\frac{2}{s^2}}
    \left[A+4\.B\left(2\.s^2+\frac{1}{s^4}\right)^3\right].
    \label{eq:CarrollC}
\end{align}
For $s>1$, we have
\begin{equation}
    I_1(s)
    =2\.s^2+\frac{1}{s^4}>3\,,
    \qquad
    \sqrt{I_2(s)}
    =\sqrt{s^4+\frac{2}{s^2}}>s^2.
\end{equation}
Hence, because $B\geq0$, we have
\begin{align}
    c(s)=\frac2C\.\sqrt{I_2(s)}\left(A+4\.B\.I_1^3(s)\right)>\frac{2(A+108\.B)}{C}\.s^2.
\end{align}
With $C>0$ we arrive at the sufficient parameter condition
\begin{equation}
    \frac{2(A+108\.B)}{C}\geq1
    \qquad\iff\qquad
    A+108\.B
    \geq
    \frac{C}{2}\,,
    \label{eq:CarrollNoTK}
\end{equation}
which ensures $c(s)>s^2>s^2-\cfrac{4\.s^2}{s^6+1}=q(s)$ for all $s>1$ and therefore excludes a radial Treloar--Kearsley degeneracy.
For the parameter set reported \cite{carroll2011strain,steinmann2012hyperelastic} for the  multiaxial deformation dataset of Treloar \cite{treloar1944stress}, we use
\begin{equation}
    A=0.15\,\mathrm{MPa}\,,
    \qquad
    B=3.1\times10^{-7}\,\mathrm{MPa}\,,
    \qquad
    C=0.095\,\mathrm{MPa}\,,
    \label{eq:CarrollParameters}
\end{equation}
with the corresponding infinitesimal shear modulus of $\mu_0 = 0.355$ MPa. 
Figure~\ref{Afshin_Carroll_Model_Treloar_Fitting}(a) demonstrates the quality of the fit, while Figure~\ref{Afshin_Carroll_Model_Treloar_Fitting}(b) illustrates the monotonic increase of the predicted Cauchy stress with respect to $\lambda$ for large stretches in the three Treloar deformation modes.
For this parameter set, we find
\begin{equation}
    A+108\.B
    =
    0.15003348\,\mathrm{MPa}
    >
    0.0475\,\mathrm{MPa}
    =
    \frac{C}{2}\,.
\end{equation}
Thus, the Carroll model with the fitted parameter set satisfies the sufficient local TK-non-degeneracy condition.

Finally, we consider the global convexity of the corresponding reduced energy $\gred(x,y)$ for the Carroll model.
We write
\begin{equation}
    W(I_1,I_2)
    =\left(A-\frac{C}{2}\right)I_1+B\.I_1^4+C\left(\frac{1}{2}\.I_1+\sqrt{I_2}\right).
    \label{eq:CarrollConvexitySplit}
\end{equation}
The invariant $I_1(x,y)=x^2+y^2+\frac{1}{x^2y^2}$ is strictly convex on $\R_+^2$.
We consider $B\geq0$ and $A>\frac C2$ which, in particular, implies the sufficient local TK-non-degeneracy condition \eqref{eq:CarrollNoTK} and is fulfilled by the material parameters in \eqref{eq:CarrollParameters}.
Moreover, $I_1^4$ is convex since $I_1>0$ and $t\mapsto t^4$ is convex and increasing on $\R_+$.
It therefore remains only to consider $\frac12\.I_1+\sqrt{I_2}$.
We identify
\begin{equation}
    \sqrt{I_2(x,y)}
    =\sqrt{\frac{1}{x^2}+\frac{1}{y^2}+x^2\.y^2}
    =\norm{v(x,y)}\,,
    \qquad
    v(x,y)\colonequals\left(\frac1x,\frac1y,x\.y\right)^T.
\end{equation}
For an arbitrary direction $h\in\R^2$, the chain rule gives
\begin{align}
    \iprod{\D[\sqrt{I_2(x,y)}],h}
    &=
    \frac{\iprod{v(x,y),\D v(x,y).h}}{\norm{v(x,y)}}\,,\\
    \iprod{\D^2[\sqrt{I_2(x,y)}].h,h}
    &=
    \frac{\norm{\D v(x,y).h}^2+\iprod{v(x,y),\D^2v(x,y).[h,h]}}{\norm{v(x,y)}}
    -\frac{\iprod{v(x,y),\D v(x,y).h}^2}{\norm{v(x,y)}^3}\,.
\end{align}
By the Cauchy-Schwarz inequality,
\begin{equation}
    \iprod{v(x,y),\D v(x,y).h}^2
    \leq
    \norm{v(x,y)}^2\norm{\D v(x,y).h}^2
    \quad\iff\quad
    \frac{\norm{\D v(x,y).h}^2}{\norm{v(x,y)}}
    -\frac{\iprod{v(x,y),\D v(x,y).h}^2}{\norm{v(x,y)}^3}\geq0
\end{equation}
and therefore
\begin{equation}
    \iprod{\D^2[\sqrt{I_2(x,y)}].h,h}
    \geq
    \frac{\iprod{v(x,y),\D^2v(x,y).[h,h]}}{\norm{v(x,y)}}\,.
\end{equation}
For the remaining term, we compute
\begin{align}
    \iprod{v(x,y),\D^2v(x,y).[h,h]}
    =
    \frac{2\.h_1^2}{x^4}+\frac{2\.h_2^2}{y^4}+2\.x\.y\.h_1h_2
    \geq
    -xy\left(h_1^2+h_2^2\right)
    \geq
    -\norm{v(x,y)}\.\norm{h}^2,
\end{align}
where we used $2\.h_1\.h_2\geq-(h_1^2+h_2^2)$ and $\norm{v(x,y)}\geq x\.y$.
Consequently,
\begin{equation}
    \iprod{\D^2[\sqrt{I_2(x,y)}].h,h}
    \geq-\norm{h}^2
    \qquad\text{and}\qquad
    \iprod{\D^2[I_1(x,y)].h,h}
    \geq2\.\norm{h}^2.
\end{equation}
Combining both estimates, we arrive at
\begin{align}
    \iprod{\D^2\left[\frac12\.I_1(x,y)+\sqrt{I_2(x,y)}\right]\!.h,h}
    \geq
    \frac12\.2\.\norm{h}^2-\norm{h}^2
    =0\,.
\end{align}
Hence $\frac12\.I_1+\sqrt{I_2}$ is convex on $\R_+^2$.
Since $A-\frac C2>0$, the first term of the energy $\left(A-\frac{C}{2}\right)I_1$ is strictly convex, while the remaining terms are convex.
Consequently, $\gred$ for the Carroll energy is strictly convex on $\R_+^2$.

%
%
%
%%%%%%%%%%%%%%%%%%%%%%%%%%%%%%%%%%%%%%%%%%%%%%%%%%%%%%%
\section{Energy model analysis in principal stretches}

Not every isotropic strain energy is most naturally expressed in terms of the principal invariants.
We therefore directly consider the spectral representation $ W(F)=g(\lambda_1,\lambda_2,\lambda_3)$ where $\lambda_1,\lambda_2,\lambda_3>0$ are the principal stretches, i.e.\ the singular values of $F$, and isotropy requires $g$ to be symmetric in its arguments.
Under incompressibility, the reduced energy is
\begin{equation}
    \gred(x,y)\colonequals g\left(x,y,\frac{1}{x\.y}\right).
    \label{eq:gredPrincipal}
\end{equation}
In the following, all derivatives of $g$ are understood to be evaluated at $\left(x,y,\frac{1}{x\.y}\right)$ unless stated otherwise.
The gradient of the reduced energy is
\begin{equation}
    \D\gred(x,y)=\left(g_{,1}-\frac{1}{x^2\.y}\.g_{,3}\,,\;g_{,2}-\frac{1}{x\.y^2}\.g_{,3}\right).
    \label{eq:principalGradient}
\end{equation}
For later use, the Hessian of the reduced energy is
\begin{equation}
    \D^2\gred(x,y)=
    \matr{
    g_{,11}-\frac{2}{x^2y}\.g_{,13}+\frac{1}{x^4y^2}\.g_{,33}+\frac{2}{x^3y}\.g_{,3}
    &
    g_{,12}-\frac{1}{xy^2}\.g_{,13}-\frac{1}{x^2y}\.g_{,23}+\frac{1}{x^3y^3}\.g_{,33}+\frac{1}{x^2y^2}\.g_{,3}
    \\
    g_{,12}-\frac{1}{xy^2}\.g_{,13}-\frac{1}{x^2y}\.g_{,23}+\frac{1}{x^3y^3}\.g_{,33}+\frac{1}{x^2y^2}\.g_{,3}
    &
    g_{,22}-\frac{2}{xy^2}\.g_{,23}+\frac{1}{x^2y^4}\.g_{,33}+\frac{2}{xy^3}\.g_{,3}
    }.
    \label{eq:principalHessian}
\end{equation}

%
%
%%%%%%%%%%%%%%%%%%%%%%%%%%%%%%%%%%%%%%%%%%%%%%%%%%%%%%%
\subsection{Equal-load equation and local TK-degeneracy}
We can express the equal-load condition introduced in \eqref{eq:TKPhi} in terms of the full spectral representation $W(F)=g(\lambda_1,\lambda_2,\lambda_3)$ as
\begin{equation}
    \Phi(x,y)=g_{,1}-g_{,2}+\frac{x-y}{x^2\.y^2}g_{,3}=0\,.
    \label{eq:principalPhi}
\end{equation}
Hence, every asymmetric equal-load state $x\neq y$ has to satisfy
\begin{equation}
    \frac{g_{,1}-g_{,2}}{x-y}+\frac{g_{,3}}{x^2\.y^2}=0\,.
    \label{eq:principalAsymmetric}
\end{equation}
On the radial branch $x=y=s$, all derivatives of $g$ are evaluated at $\left(s,s,\frac{1}{s^2}\right)$.
Using the symmetry of $g$ here, i.e.\ $g_{,11}=g_{,22}$ and $g_{,13}=g_{,23}$, the two eigenvalues introduced in \eqref{eq:HessianEigenvalues} reduce to
\begin{align}
    \omega_{\rm rad}(s)&=\D^2\gred_{11}+\D^2\gred_{12}=g_{,11}+g_{,12}-\frac{4}{s^3}g_{,13}+\frac{2}{s^6}g_{,33}+\frac{3}{s^4}g_{,3}\,,\notag\\
    \omega_{\rm TK}(s)&=\D^2\gred_{11}-\D^2\gred_{12}=g_{,11}-g_{,12}+\frac{1}{s^4}g_{,3}\,.
    \label{eq:principalEigenvalues}
\end{align}
Therefore, we have the local radial Treloar--Kearsley degeneracy condition $\omega_{\rm TK}(s)=0$. Consequently, the sufficient condition
\begin{equation}
    g_{,11}\left(s,s,\frac{1}{s^2}\right)-g_{,12}\left(s,s,\frac{1}{s^2}\right)+\frac{1}{s^4}g_{,3}\left(s,s,\frac{1}{s^2}\right)>0
    \qquad\forall\;s>1
    \label{eq:principalTKcondition}
\end{equation}
excludes local radial TK-degeneracy.

A stronger global conclusion follows for a chosen spectral representative $g$ if $g$ is convex and $g_{,3}>0$ on the relevant domain.
Indeed, for $x>y$ and $z=\frac{1}{x\.y}$, symmetry and convexity of $g$ imply
\begin{equation}
    0\leq\iprod{\D g(x,y,z)-\D g(y,x,z),\matr{x-y\\y-x\\0}}
    =2\.(x-y)(g_{,1}(x,y,z)-g_{,2}(x,y,z))\,.
\end{equation}
Hence $g_{,1}-g_{,2}\geq0$ for $x>y$.
If additionally $g_{,3}>0$, then $\Phi(x,y)>0$ for $x>y$, and by symmetry $\Phi(x,y)<0$ for $x<y$.
Thus $x=y$ is the only equal-load solution, and asymmetric Treloar--Kearsley states are excluded altogether.
This is a sufficient condition on the chosen spectral representative $g$.
Since an incompressible energy only fixes the restriction of $g$ to $\lambda_1\lambda_2\lambda_3=1$, convexity properties of an extension away from that constraint are not intrinsic to the incompressible constitutive law.

%
%
%
%%%%%%%%%%%%%%%%%%%%%%%%%%%%%%%%%%%%%%%%%%%%%%%%%%%%%%%
\subsection{Valanis--Landel energies}

A particularly important class of energies expressed directly in the principal stretches is the Valanis--Landel form
\begin{equation}
    g(\lambda_1,\lambda_2,\lambda_3)=f(\lambda_1)+f(\lambda_2)+f(\lambda_3)\,.
\end{equation}
Under incompressibility,\footnote{The Valanis--Landel representative is not unique:
for any $\kappa\in\R$, replacing $f(\lambda)\mapsto f(\lambda)+\kappa\log\lambda$ leaves $\gred$ unchanged because $\log\lambda_1+\log\lambda_2+\log\lambda_3=0$. The global criterion below should therefore be understood as a sufficient condition requiring the existence of a representative with the stated properties.}
\begin{equation}
    \gred(x,y)=f(x)+f(y)+f\biggl(\frac{1}{x\.y}\biggr)\,.
\end{equation}
The equal-load condition \eqref{eq:principalPhi} becomes
\begin{equation}
    \Phi(x,y)=f'(x)-f'(y)+f'\biggl(\frac{1}{x\.y}\biggr)\.\frac{x-y}{x^2\.y^2}=0\,.
    \label{eq:VLphi}
\end{equation}
Assume that a Valanis--Landel representative can be chosen such that $f$ is convex and strictly increasing.
Without loss of generality, let $x>y$.
Then $f'(x)-f'(y)\geq0$, while
\begin{equation}
    f'\biggl(\frac{1}{x\.y}\biggr)\.\frac{x-y}{x^2\.y^2}>0\,.
\end{equation}
Hence \eqref{eq:VLphi} cannot be satisfied for $x\neq y$, and asymmetric equal-load solutions are excluded globally.
The local result follows immediately from \eqref{eq:principalTKcondition}.
Since $g_{,11}=f''(\lambda_1)$, $g_{,12}=0$ and $g_{,3}=f'(\lambda_3)$, we obtain $\omega_{\rm TK}(s)$ for Valanis--Landel.
Consequently,
\begin{equation}
    \omega_{\rm TK}(s)=f''(s)+\frac{1}{s^4}f'\biggl(\frac{1}{s^2}\biggr)>0
    \qquad\forall\;s>1
    \label{eq:VLTKeigenvalue}
\end{equation}
is sufficient to exclude a local radial TK-degeneracy.

The same assumptions also give a particularly simple convexity result for the reduced energy.
The mapping $(x,y)\mapsto\frac{1}{x\.y}$ is strictly convex on $\Rp^2$.
Hence, if $f$ is convex and non-decreasing, each term in
\begin{equation}
    \gred(x,y)=f(x)+f(y)+f\biggl(\frac{1}{x\.y}\biggr)
\end{equation}
is convex.
If $f'>0$, the last term is strictly convex and therefore $\gred$ is strictly convex.

%
%
%%%%%%%%%%%%%%%%%%%%%%%%%%%%%%%%%%%%%%%%%%%%%%%%%%%%%%%
\subsection{Hencky and exponentiated Hencky energies}

As a first example which does not satisfy the monotonicity assumptions of the preceding subsection, consider the incompressible quadratic Hencky energy
\begin{equation}
    g_{\rm H}(\lambda_1,\lambda_2,\lambda_3)=\mu\left[(\log\lambda_1)^2+(\log\lambda_2)^2+(\log\lambda_3)^2\right],\qquad \mu>0\,.
\end{equation}
This is of Valanis--Landel type with
\begin{equation}
    f(\lambda)=\mu\.(\log\lambda)^2\,,
    \qquad f'(\lambda)=\frac{2\mu\.\log\lambda}{\lambda}\,,
    \qquad f''(\lambda)=\frac{2\mu\.(1-\log\lambda)}{\lambda^2}\,.
\end{equation}
Using \eqref{eq:VLTKeigenvalue}, we obtain
\begin{align}
    \omega_{\rm TK}(s)
    &=\frac{2\mu}{s^2}(1-\log s)+\frac{1}{s^4}\frac{2\mu\log(\frac{1}{s^2})}{\frac{1}{s^2}}
    =\frac{2\mu}{s^2}\left(1-3\log s\right).
\end{align}
Thus, the incompressible quadratic Hencky energy develops a local radial TK-degeneracy at $s_{\rm TK}=\sqrt[3]{e}$.
For the quadratic Hencky energy, this local degeneracy indeed gives rise to an actual asymmetric equal-load branch.
The reduced equal-load function is
\begin{equation}
    \Phi_{\rm H}(x,y)
    =2\mu\left[\frac{2\log x+\log y}{x}-\frac{2\log y+\log x}{y}\right].
\end{equation}
For $x\neq y$, define $\Psi_{\rm H}(x,y)\colonequals\frac{\Phi_{\rm H}(x,y)}{x-y}$ and extend $\Psi_{\rm H}$ continuously to the radial branch.
Then
\begin{equation}
    \Psi_{\rm H}(s,s)
    =\omega_{\rm TK}(s)
    =\frac{2\mu}{s^2}\left(1-3\log s\right).
\end{equation}
At $s_\ast=\sqrt[3]{e}$ we have $\Psi_{\rm H}(s_\ast,s_\ast)=0$.
Since $\Phi_{\rm H}(y,x)=-\Phi_{\rm H}(x,y)$, the factored function $\Psi_{\rm H}$ is symmetric, i.e.\ $\Psi_{\rm H}(x,y)=\Psi_{\rm H}(y,x)$, and therefore $\Psi_{{\rm H},x}(s,s)=\Psi_{{\rm H},y}(s,s)$.
Moreover, differentiating
$\Psi_{\rm H}(s,s)=\omega_{\rm TK}(s)$
along the radial branch gives
\begin{equation}
    \Psi_{{\rm H},x}(s,s)+\Psi_{{\rm H},y}(s,s)
    =\omega_{\rm TK}'(s)
    =\frac{2\.\mu}{s^3}(6\log s-5)\,.
\end{equation}
Hence, at $s_\ast=\sqrt[3]{e}$,
\begin{equation}
    \Psi_{{\rm H},x}(s_\ast,s_\ast)
    =\Psi_{{\rm H},y}(s_\ast,s_\ast)
    =\frac12\.\omega_{\rm TK}'(s_\ast)
    =\frac{\mu}{s_\ast^3}(6\log s_\ast-5)
    =-\frac{3\mu}{e}\neq0\,.
\end{equation}
The implicit-function theorem therefore provides a local solution curve
\begin{equation}
    y=h(x)\,,
    \qquad h(s_\ast)=s_\ast\,,
    \qquad\Psi_{\rm H}(x,h(x))=0\,,
    \qquad h'(s_\ast)
    =-\frac{\Psi_{{\rm H},x}(s_\ast,s_\ast)}{\Psi_{{\rm H},y}(s_\ast,s_\ast)}
    =-1\,.
\end{equation}
Since the radial branch $y=x$ has slope $+1$, the two curves intersect orthogonally.
Thus, except at $(s_\ast,s_\ast)$ itself, the local solutions of $\Psi_{\rm H}=0$ satisfy $x\neq y$ and hence define an actual asymmetric equal-load branch.
Therefore, the quadratic Hencky energy exhibits a local Treloar--Kearsley branch at $s_\ast=\sqrt[3]{e}$.

The incompressible exponentiated Hencky energy may be written as
\begin{equation}
    g_{\rm eH}(\lambda_1,\lambda_2,\lambda_3)
    =\frac{\mu}{k}\left(e^{k\left[(\log\lambda_1)^2+(\log\lambda_2)^2+(\log\lambda_3)^2\right]}-1\right),
    \qquad k,\mu>0\,.
\end{equation}
We note that the exponentiated Hencky energy is a strictly increasing scalar transformation of the quadratic Hencky energy,
\begin{equation}
    g_{\rm eH}=\phi(g_{\rm H}),
    \qquad
    \phi(z)=\frac{\mu}{k}\left(e^{\frac{k}{\mu}z}-1\right),
    \qquad
    \phi'(z)=e^{\frac{k}{\mu}z}>0\,.
\end{equation}
Consequently, the corresponding reduced energies satisfy
\begin{equation}
    \D\gred_{\rm eH}(x,y)
    =e^{\frac{k}{\mu}\gred_{\rm H}(x,y)}\.\D\gred_{\rm H}(x,y)
    \qquad\implies\qquad
    \Phi_{\rm eH}(x,y)
    =e^{\frac{k}{\mu}\gred_{\rm H}(x,y)}\.\Phi_{\rm H}(x,y)\,.
\end{equation}
Since the exponential factor is strictly positive,
\begin{equation}
    \Phi_{\rm eH}(x,y)=0
    \qquad\iff\qquad
    \Phi_{\rm H}(x,y)=0\,.
\end{equation}
Thus, the quadratic and exponentiated Hencky energies possess exactly the same equal-load curves and, in particular, the same local asymmetric Treloar--Kearsley branch through $s_{\rm TK}=\sqrt[3]{e}$.
%
%
%
%
%

%
%
%
%%%%%%%%%%%%%%%%%%%%%%%%%%%%%%%%%%%%%%%%%%%%%%%%%%%%%%%
\section{Conclusion}

\begin{figure}[h!]
    \centering
    \def\tikzA{6}
    \begin{tikzpicture}[
        scale=1,
        transform shape,
        box/.style={draw,rounded corners,align=center,inner sep=5pt,text width=4.0cm},
        note/.style={align=center,font=\small},
        arrow/.style={
            thick,
            -{Latex[length=2mm]}
        },
        impl/.style={
            thick,
            double,
            double distance=1pt,
            -{Implies}
        },
        iff/.style={
            thick,
            double,
            double distance=1pt,
            {Implies}-{Implies}
        }
    ]
        \node[box] (inj) at (-\tikzA,2.5) {global injectivity of\\ $(x,y)\mapsto\D\gred(x,y)$};
        \node[box] (monotone) at (-\tikzA,1) {strict monotonicity of\\ $(x,y)\mapsto\D\gred(x,y)$};
        \node[box] (convex) at (-\tikzA,-0.5) {$\D^2\gred(x,y)\in\Sym^{++}(2)$\\for all $(x,y)\in\Rp^2$};
        \node[box] (contour) at (-\tikzA,-2.5) {sublevel sets of $\gred$ are convex};

        \node[box,text width=3.1cm] (det2) at (-1.9,1) {$\det\D^2\gred(x,y)>0$};
        
        \node[box,text width=4.4cm] (asym) at (0,2.5) {asymmetric equal-load state\\$\Phi(x,y)=\D\gred_1-\D\gred_2=0\,,$\\ $x\neq y$};
        \node[box] (branch) at (0,-0.5) {actual TK-branch\\connected to $x=y=s$};
        \node[box] (main) at (0,-2.5) {$\displaystyle\frac{W_{,1}}{W_{,2}}>\frac{s^8-3\.s^2}{s^6+1}\,,\;\forall\;s>1$};

        \node[box] (rad) at (\tikzA,2.5) {radial degeneracy\\$\omega_{\rm rad}(s)=0$};
        \node[box,text width=5.8cm] (det) at (\tikzA-0.9,1) {$\det\D^2\gred(s,s)=\omega_{\rm rad}(s)\.\omega_{\rm TK}(s)=0$};
        \node[box] (deg) at (\tikzA,-0.5) {local TK-degeneracy\\$\omega_{\rm TK}(s)=0$};
        \node[box] (nondeg) at (\tikzA,-2.5) {positive local TK-stiffness\\$\omega_{\rm TK}(s)>0$};

        \draw[impl] (convex) -- (monotone);
        \draw[impl] (monotone) -- (inj);
        \draw[impl] (convex) -- (contour);
        \draw[arrow] (inj) -- node[note,below]{excludes} (asym);
        \draw[impl] (branch) -- (asym);
        \draw[arrow] (branch) -- node[note,below]{necessary\\(not sufficient)} (deg);
        \draw[arrow] (main) -- node[note,left]{excludes} (branch);
        \draw[impl] (rad) -- ([xshift=-12pt]rad.south|-det.north);
        \draw[impl] (deg) -- ([xshift=12pt]rad.south|-det.south);
        \draw[iff] (main) -- (nondeg);  
        \draw[impl] (convex) -- (det2);
        \draw[arrow] (det2) --node[note,below]{excludes} (det);
        
        \node[note] at (-\tikzA,-3.3) {(not conversely)};
    \end{tikzpicture}
    \caption{Various relations of an incompressible energy $W(I_1,I_2)=\gred(x,y)$ in the context of Treloar--Kearsley bifurcation subjected to equal dead loads.
    The equivalences involving $c(s)=\frac{W_{,1}}{W_{,2}}$ assume $W_{,2}>0$ along the radial branch $x=y=s$.
    Positive local TK-stiffness excludes the emergence of an asymmetric branch from the considered radial state.
    Since it is a condition evaluated only along the radial branch, however, it does not by itself provide any global information on the possible existence of disconnected asymmetric equal-load states.}
    \label{fig:overview}
\end{figure}
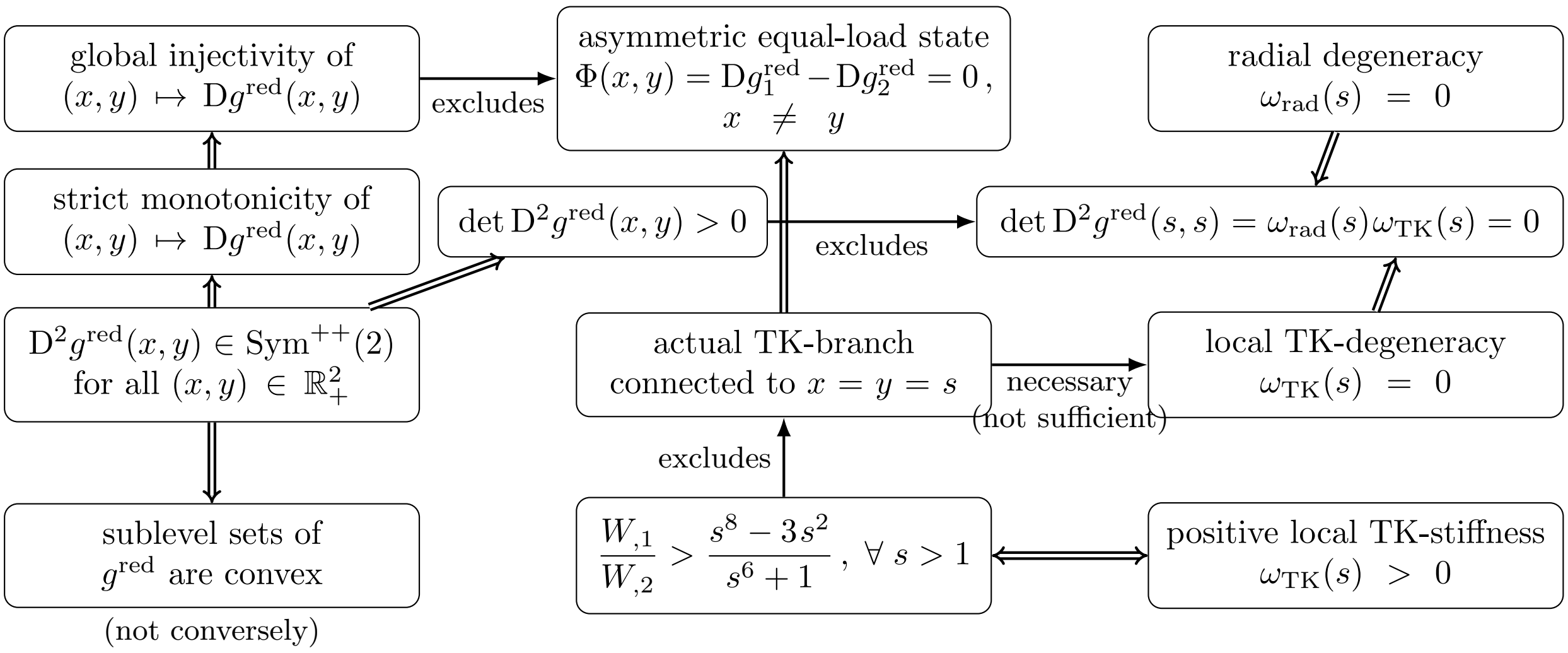

We have distinguished several notions connected to the Treloar--Kearsley problem.
Global injectivity of the plane-stress stress-stretch mapping is a strong uniqueness requirement on the complete deformation domain.
The existence of asymmetric equal-load states $x\neq y$ is governed instead by the nonlinear scalar equation
\begin{equation}
    \Phi(x,y)=\D\gred_1(x,y)-\D\gred_2(x,y)=0\,,
\end{equation}
whereas the condition $\omega_{\rm TK}(s)=0$ only characterizes the local loss of symmetry-breaking stiffness along the radial branch $x=y=s$.
Thus, an actual TK-branch requires local TK-degeneracy at the bifurcation point, but local degeneracy alone is not sufficient, see Figure~\ref{fig:overview}.

For invariant-based energies with $W_{,2}>0$, the local condition is equivalently expressed by
\begin{equation}
    c(s)=\frac{W_{,1}(I_1(s),I_2(s))}{W_{,2}(I_1(s),I_2(s))}
    =\frac{s^8-3s^2}{s^6+1}
    =q(s)\,.
\end{equation}
Accordingly, $c(s)>q(s)$ provides an efficient constitutive condition for excluding local radial TK-degeneracy.
The examples considered throughout this work demonstrate that this requirement is substantially weaker than global convexity of $\gred$ or global uniqueness of equal-load equilibria.
In particular, the non-convex reduced energy considered in Section~\ref{sec:nonConvexCandidate} remains locally TK-nondegenerate, while the marginal construction in Appendix~\ref{app:marginalTK} shows that even $\omega_{\rm TK}(s)=0$ along the entire radial branch need not generate an asymmetric equal-load solution.
More concretely, strictly increasing $I_1$-only energies exclude asymmetric equal-load states globally, whereas strictly increasing $I_2$-only energies possess the universal TK-point $s_{\rm TK}=\sqrt[6]{3}$ together with a universal asymmetric equal-load curve.
Every two-parameter Mooney--Rivlin model with positive coefficients reaches a unique local radial TK-degeneracy point.
The exponential examples demonstrate that both unavoidable and globally excluded radial TK-degeneracy can occur within closely related constitutive families, while the Carroll model illustrates the sufficient criterion on a model fitted to multiaxial data.
For principal-stretch energies, the Valanis--Landel formula \eqref{eq:VLTKeigenvalue} and the Hencky value $s_{\rm TK}=\sqrt[3]{e}$ provide analogous explicit criteria.
Finally, Appendix~\ref{app:marginalTK} shows that local TK-degeneracy alone does not imply the existence of an asymmetric equal-load state.

%
%
%
%%%%%%%%%%%%%%%%%%%%%%%%%%%%%%%%%%%%%%%%%%%%%%%%%%

\subsection{The usefulness of the devised constitutive conditions for automated model discovery}\label{sec:neuralNetworks}

The advent of machine learning techniques has allowed the automated discovery of correlative relationships that are constructed directly from the data, to model the subject datasets and deformations.
While data-driven methods promise to change the landscape of modelling and improve its accuracy over classically prescribed constitutive models (see \cite{holthusen2026benchmarking,dammass2025invariants} for recent benchmark studies of various machine-learning methods), a certain trend appears to be emerging beyond practical considerations such as robustness, accuracy and computational cost: different deformation datasets for the same material may lead to different discovered modelling trends.
That is, on using a given set of data, a specific model may be discovered; however, on using another set of data from different deformation modes of the same material, a different correlation may be obtained.
This diversity may become even more pronounced when different material classes are considered, since different datasets can favour different constitutive representations.

This variety of discovered models poses challenges for model tractability and for the interpretability and identifiability of the ensuing parameters.
It is also of note that this assortment of discovered models appears to point to the tendency of the machine learning techniques in hyperelasticity to depart from finding a more unified, comprehensive, material \emph{law} with a broad(er) applicability.

Here perhaps lies the potential for the two approaches, namely the automated model discovery and the classical constitutive modelling, to meet.
In the absence of a \textit{universal} constitutive law, constitutive \textit{conditions} may be derived and applied to machine learning techniques, to ensure discovery of simple, suitable and tractable classes of models.
Those conditions may further be enhanced to impose more advanced properties to guarantee obtaining physically meaningful extrapolations, e.g.\ see \cite{agn_wollner2026concurrent}, fewer model parameters ideally with direct physical relevance, and a stable identification of material parameters by and large independent of the used experimental datasets, \textit{inter alia}.
Contributions such as the present one aim to enlarge this set of constitutive conditions and thereby facilitate meaningful benchmarking of discovered models.

In that spirit, the present analysis provides an additional constitutive condition that may be incorporated into automated model discovery.
For invariant-based energies with $W_{,2}>0$, imposing
\begin{equation}
    \frac{W_{,1}(I_1(s),I_2(s))}{W_{,2}(I_1(s),I_2(s))}>\frac{s^8-3s^2}{s^6+1}
    \qquad\forall\;s>1
\end{equation}
guarantees positive local TK-stiffness along the radial tensile branch and therefore excludes a Treloar--Kearsley bifurcation emerging from that branch.
This condition is logically distinct from other constitutive requirements such as polyconvexity and Hill's inequality and may therefore be imposed alongside them, depending on the intended application.

\footnotesize
\section{References}
\printbibliography[heading=none]
\small
\captionsetup{font=small}

%
%
%
%%%%%%%%%%%%%%%%%%%%%%%%%%%%%%%%%%%%%%%%%%%%%%%%%%%%%%%

\begin{appendix}

%
%
%
%%%%%%%%%%%%%%%%%%%%%%%%%%%%%%%%%%%%%%%%%%%%%%%%%%%%%%%

\section{Plane-stress Biot stress and the reduced energy $\gred$}
\label{app:planeStressBiot}

We briefly justify the relation between the reduced energy $\gred$ and the in-plane principal Biot stresses used in Section~\ref{sec:TKBifurcationCondition}.
We follow the notation for incompressible Biot stresses introduced in \cite{agn_voss2026TBiotLog}.

Consider an isotropic elastic energy $W\col\GLp(3)\to\R$ and its representation $\What(U)=W(F)$ in terms of the right stretch tensor $U=\sqrt{F^T F}\in\Symp(3)$.
For an incompressible material, the full extrinsic Biot-stress tensor is
\begin{equation}
    \TBiot^{\rm ext}(U)
    =\D_U\What(U)-p\,U^{-1},
    \label{eq:appExtrinsicBiot}
\end{equation}
where $p\in\R$ is the Lagrange multiplier associated with the constraint $\det U=1$. 
Let $\lambda_1,\lambda_2,\lambda_3\in\Rp$ denote the eigenvalues of $U$ and consider the isotropic spectral representation as well as the principal values
\begin{equation}
    g(\lambda_1,\lambda_2,\lambda_3)
    =\What\bigl(\diag(\lambda_1,\lambda_2,\lambda_3)\bigr)\,,
    \qquad\quad
    t_i^{\rm ext}
    =\frac{\partial g}{\partial\lambda_i}-\frac{p}{\lambda_i}\,,
    \qquad i=1,2,3\,.
    \label{eq:appExtrinsicBiotPrincipal}
\end{equation}
For the plane-stress representative, the third principal direction is distinguished.
For the diagonal principal stretches considered here, incompressibility gives $\sigma_i=\lambda_i\.t_i^{\rm ps}$ and since $\lambda_i>0$, the conditions $\sigma_3=0$ and $t_3^{\rm ps}=0$ are equivalent.
We therefore impose $t_3^{\rm ps}=0$.
Using \eqref{eq:appExtrinsicBiotPrincipal}, this determines the pressure as $p^{\rm ps}=\lambda_3\frac{\partial g}{\partial\lambda_3}$.
Consequently, the principal values of the plane-stress Biot-stress tensor are
\begin{align}
    t_1^{\rm ps}
    =\frac{\partial g}{\partial\lambda_1}-\frac{\lambda_3}{\lambda_1}\.\frac{\partial g}{\partial\lambda_3}\,, \quad
    \qquad t_2^{\rm ps}
    =\frac{\partial g}{\partial\lambda_2}-\frac{\lambda_3}{\lambda_2}\.\frac{\partial g}{\partial\lambda_3}\,, \quad
    \qquad t_3^{\rm ps}=0\,.
    \label{eq:appBiot123}
\end{align}
Equivalently, if $N_3$ denotes the projector onto the distinguished third principal direction,\footnote{Indeed, since $\D_U\What(U)$ and $U$ are coaxial,
\begin{equation}
    \iprod{\D_U\What(U)\.U,N_3}
    =\lambda_3\frac{\partial g}{\partial\lambda_3}
    =p^{\rm ps}\,.
\end{equation}}
the corresponding tensor representative is
\begin{equation}
    \TBiot^{\rm ps}(U)
    =\D_U\What(U)-\iprod{\D_U\What(U)\.U,N_3}\.U^{-1}.
    \label{eq:appPlaneStressBiotTensor}
\end{equation}
Under incompressibility, i.e.\ $\lambda_3=\frac{1}{\lambda_1\lambda_2}$, we introduce the reduced energy $\gred(\lambda_1,\lambda_2)\colonequals g\bigl(\lambda_1,\lambda_2,\frac{1}{\lambda_1\lambda_2}\bigr)$.
Since
\begin{equation}
    \frac{\partial\lambda_3}{\partial\lambda_1}
    =-\frac{1}{\lambda_1^2\lambda_2}
    =-\frac{\lambda_3}{\lambda_1}\,,
    \qquad
    \frac{\partial\lambda_3}{\partial\lambda_2}
    =-\frac{1}{\lambda_1\lambda_2^2}
    =-\frac{\lambda_3}{\lambda_2}\,,
    \label{eq:appLambda3Derivatives}
\end{equation}
the chain rule yields
\begin{align}
    \frac{\partial\gred}{\partial\lambda_1}
    =\frac{\partial g}{\partial\lambda_1}+\frac{\partial g}{\partial\lambda_3}\.\frac{\partial\lambda_3}{\partial\lambda_1}
    =\frac{\partial g}{\partial\lambda_1}-\frac{\lambda_3}{\lambda_1}\.\frac{\partial g}{\partial\lambda_3}
    =t_1^{\rm ps},
    \qquad \frac{\partial\gred}{\partial\lambda_2}
    =\frac{\partial g}{\partial\lambda_2}+\frac{\partial g}{\partial\lambda_3}\.\frac{\partial\lambda_3}{\partial\lambda_2}
    =\frac{\partial g}{\partial\lambda_2}-\frac{\lambda_3}{\lambda_2}\.\frac{\partial g}{\partial\lambda_3}
    =t_2^{\rm ps}.
\end{align}
Therefore,
\begin{equation}
    \matr{t_1^{\rm ps}(\lambda_1,\lambda_2)\\ t_2^{\rm ps}(\lambda_1,\lambda_2)}
    =\D\gred(\lambda_1,\lambda_2)\,.
    \label{eq:appReducedBiot}
\end{equation}
With the notation $\lambda_1=x$ and $\lambda_2=y$ used in Section~\ref{sec:TKBifurcationCondition}, this gives
\begin{equation}
    \tBiot^{\rm red}(x,y)
    =\matr{t_1^{\rm ps}(x,y)\\ t_2^{\rm ps}(x,y)}
    =\D\gred(x,y)\,.
\end{equation}

%
%
%
%%%%%%%%%%%%%%%%%%%%%%%%%%%%%%%%%%%%%%%%%%%%

\section{The marginal TK-degeneracy candidate}
\label{app:marginalTK}
Starting from the candidate introduced in Section~\ref{sec:marginalTKCandidate}, we construct the marginal TK-degeneracy energy $W_{\rm crit}$, i.e.\ an energy that satisfies the equality case of the local radial TK-degeneracy condition $c(s)=q(s)$ for all $s>1$.
Thus, the marginal TK-degeneracy candidate has zero stiffness of the radial solution with respect to symmetry-breaking perturbations.
We repeat that this is only a necessary condition for an asymmetric TK-branch to emerge from the radial state but does not itself guarantee its existence.
The construction is used solely as a mathematical counterexample separating local TK-degeneracy from the existence of an actual asymmetric branch.
In particular, it has zero infinitesimal shear modulus $\mu=2\bigl[W_{{\rm crit},1}(3,3)+W_{{\rm crit},2}(3,3)\bigr]=2(-1+1)=0$ and it is not intended to satisfy the weak empirical inequalities assumed in Section~\ref{sec:energyModelAnalysis}.

We retain the additive structure $W_{\rm crit}(I_1,I_2)=f_{\rm crit}(I_1)+I_2$.
Since $W_{{\rm crit},2}=1$, the marginal condition requires
\begin{equation}
    f_{\rm crit}'\left(2s^2+\frac{1}{s^4}\right)=c(s)=q(s)
    = s^2-\frac{4s^2}{s^6+1}
    \qquad\forall\;s>1\,.
    \label{eq:marginalPrescription}
\end{equation}
To construct $f_{\rm crit}$, we introduce $t\colonequals s^2>1$.
Along the radial branch, the first invariant and the marginal TK-function are then given by
\begin{equation}
    I_1(t)=2t+\frac{1}{t^2}\,,
    \qquad q(t)\colonequals t-\frac{4t}{t^3+1}\,.
    \label{eq:marginalParametrization}
\end{equation}
Since $I_1'(t)=2-\frac{2}{t^3}>0$ for all $t>1$, the map $t\mapsto I_1(t)$ is strictly increasing on the equibiaxial tensile branch.
Thus, the prescription \eqref{eq:marginalPrescription} uniquely determines $f_{\rm crit}$, up to an additive constant, through $f_{\rm crit}'(I_1(t))=q(t)$.
By continuity, this defines $f_{\rm crit}$ on the complete invariant range $I_1\in[3,\infty)$ relevant to the radial tensile branch.
Using the chain rule, we obtain
\begin{align}
    \ddt f_{\rm crit}(I_1(t))
    &=f_{\rm crit}'(I_1(t))\.I_1'(t)
    =\left(t-\frac{4t}{t^3+1}\right)\left(2-\frac{2}{t^3}\right)
    \notag\\
    &=\frac{2(t^3-1)(t^3-3)}{t^2(t^3+1)}
    =2t+\frac{6}{t^2}+\frac{16}{3(t+1)}-\frac{16(t+1)}{3(t^2-t+1)}\,.
    \label{eq:marginalDerivative}
\end{align}
Integrating \eqref{eq:marginalDerivative} yields
\begin{align}
    F(t)\colonequals
    t^2-\frac{6}{t}+\frac{16}{3}\log(t+1)-\frac{8}{3}\log(t^2-t+1)-\frac{16\sqrt{3}}{3}\.\arctan\left(\frac{2t-1}{\sqrt{3}}\right),
    \label{eq:marginalPrimitive}
\end{align}
up to an irrelevant additive constant.
It remains to express $t$ in terms of $I_1$.
Introducing $r=\frac1t$, the relation $I_1=2t+\frac{1}{t^2}$ is equivalent to $r^3-I_1r+2=0$.
The root corresponding to the tensile branch $t\geq1$, or equivalently $0<r\leq1$, is
\begin{equation}
    r(I_1)=2\sqrt{\frac{I_1}{3}}\.
    \sin\left[\frac13\.\arcsin\left(\frac{3\sqrt{3}}{I_1^{3/2}}\right)\right],
    \qquad t(I_1)=\frac{1}{r(I_1)}\,.
    \label{eq:marginalCandidateTerm2}
\end{equation}
Consequently, the marginal function is explicitly given by $f_{\rm crit}(I_1)=F(t(I_1))$ using \eqref{eq:marginalPrimitive} and \eqref{eq:marginalCandidateTerm2} and satisfies
\begin{equation}
    c(s)=f_{\rm crit}'\left(2s^2+\frac{1}{s^4}\right)
    =s^2-\frac{4s^2}{s^6+1}=q(s)
    \qquad\forall\;s>1\,.
\end{equation}
Thus, the local TK-condition is marginally satisfied at every point of the radial tensile branch, i.e.\ $\omega_{\rm TK}(s)=0$ for all $s>1$.
Equivalently,
\begin{equation}
    \D^2\gred(s,s).\matr{1\\-1}=0\,,
    \qquad\forall\;s>1\,.
\end{equation}

%
%
%%%%%%%%%%%%%%%%%%%%%%%%
\subsection{Local TK-degeneracy without an asymmetric equal-load branch}
\label{app:marginalTK2}
The condition $\omega_{\rm TK}=0$ is only a necessary local condition for the emergence of an asymmetric branch and does not, by itself, imply the existence of such a branch.
In fact, for the particular marginal energy constructed above, no asymmetric equal-load solution exists.
A genuine Treloar--Kearsley branch would additionally require off-diagonal solutions of the factored equal-load equation approaching the radial state.
To see this, let $p\colonequals x\.y$.
For $x\neq y$, the equal-load equation \eqref{eq:TKasymmetric} becomes
\begin{equation}
    f_{\rm crit}'(I_1)=R_{I_1}(p)
    \colonequals
    \frac{p^4-I_1+\frac{1}{p^2}-p}{p^3+1}\,,
    \qquad\qquad f_{\rm crit}'(I_1(s))=s^2-\frac{4s^2}{s^6+1}\,.
    \label{eq:marginalR}
\end{equation}
It is important to distinguish this nonlinear equation on the left from the local condition on the right derived on the radial branch $x=y=s$.
Indeed, the latter only implies that the linearized symmetry-breaking stiffness vanishes, i.e.\ $\omega_{\rm TK}(s)=0$.
Equivalently, writing the equal-load equation in the factored form $\Phi(x,y)=(x-y)\.\Psi_{\rm crit}(x,y)$, the marginal condition states that $\Psi_{\rm crit}(s,s)=0$.
However, a genuine Treloar--Kearsley branch would additionally require solutions of $\Psi_{\rm crit}(x,y)=0$ for some $x\neq y$.
We now show that such solutions do not exist for $f_{\rm crit}$.

For the arbitrary state $(x,y)$ we define the unique radial parameter $t\geq1$ from \eqref{eq:marginalParametrization} such that $I_1(x,y)=I_1(t)=2\.t+\frac{1}{t^2}$.
Thus, $t$ is the squared stretch of the unique radial state having the same value of $I_1$ as the possibly asymmetric state $(x,y)$.
By construction of $f_{\rm crit}$ we have
\begin{equation}
    f_{\rm crit}'(I_1(x,y))
    =f_{\rm crit}'(I_1(t))
    =q(t)
    \colonequals t-\frac{4t}{t^3+1}\,.
    \label{eq:marginalq}
\end{equation}
We now compare the product $p=xy$ with the radial parameter $t$.
Using $x^2+y^2\geq2\.xy=2\.p$, we obtain
\begin{equation}
    I_1(t)
    =I_1(x,y)
    =x^2+y^2+\frac{1}{x^2y^2}
    \geq2p+\frac{1}{p^2}
    =I_1(p)\,.
    \label{eq:marginalAdmissibility}
\end{equation}
If $0<p<1$, then $p<t$ follows immediately from $t\geq1$.
If $p\geq1$, then both $p$ and $t$ belong to $[1,\infty)$, where $I_1$ is strictly increasing, and \eqref{eq:marginalAdmissibility} therefore implies $p\leq t$.
If $p=t$, then equality must hold in \eqref{eq:marginalAdmissibility}, and therefore
\begin{equation}
    x^2+y^2=2\.p=2\.xy
    \qquad\implies\qquad
    x=y\,.
\end{equation}
Consequently, every asymmetric state $x\neq y$ satisfies $p<t$.
Next, substituting $I_1=I_1(t)$ into \eqref{eq:marginalR} and subtracting $q(t)$, direct factorization gives
\begin{equation}
    R_{I_1(t)}(p)-q(t)
    =\frac{(p-t)\.K(p,t)}{p^2t^2(p^3+1)(t^3+1)}\,,
    \label{eq:marginalDifference}
\end{equation}
where
\begin{align}
    K(p,t)=(2\.p^2\.t^2-p-t)\left(\frac12\.p^3\.t^3+\frac12\.p^3+\frac94\.p^2\.t+\frac94\.p\.t^2+\frac32\.t^3+\frac74\right)+\frac14\left(2\.p^4+11\.p^3\.t+11\.p\.t^3+3\.p+2\.t^4+3\.t\right).
    \label{eq:marginalK}
\end{align}
From inequality \eqref{eq:marginalAdmissibility} and $p<t$ we obtain
\begin{equation}
    I_1(t)-I_1(p)
    =\frac{(t-p)\left(2\.p^2t^2-p-t\right)}{p^2t^2} \geq0
    \qquad\implies\qquad
    2p^2t^2-p-t\geq0\,.
\end{equation} 
All remaining terms in \eqref{eq:marginalK} are strictly positive for $p,t>0$, and hence $K(p,t)>0$.
Since $p-t<0$, expression \eqref{eq:marginalDifference} yields
\begin{equation}
    R_{I_1(t)}(p)<q(t)=f_{\rm crit}'(I_1(t))
    \qquad\forall\; x\neq y\,.
\end{equation}
Thus, the asymmetric equal-load equation \eqref{eq:marginalR} cannot be satisfied for any $x\neq y$.
The marginal energy therefore admits no off-diagonal equal-load state anywhere in the positive stretch quadrant, although $\omega_{\rm TK}(s)=0$ at every point of the radial tensile branch.
In particular, it admits no asymmetric Treloar--Kearsley branch.
This demonstrates that the vanishing of the local symmetry-breaking eigenvalue is a necessary, but not sufficient, condition for an actual Treloar--Kearsley bifurcation.
\end{appendix}
\end{document}